\documentclass[a4paper,11pt]{amsart}
  \usepackage{amsmath, amssymb}
  \usepackage{amsopn}	 \usepackage{amstext}
  \usepackage{amsthm}	 \usepackage{amscd}
  \usepackage{amsgen}	 \usepackage{latexsym}
  \usepackage{enumerate}
  \usepackage{graphicx} \usepackage{color}
\newtheorem{thm}{Theorem}[section]
\newtheorem{crl}[thm]{Corollary}
\newtheorem{prop}[thm]{Proposition}
\newtheorem{lem}[thm]{Lemma}

\theoremstyle{definition}

\newtheorem{rem}[thm]{Remark}

\newcommand{\bpf}{\noindent{\it Proof. }}
\newcommand{\epf}{\hfill $\Box$}
 \newcommand{\R}{{\mathbf R}}  \newcommand{\C}{{\mathbf C}}
   \newcommand{\Z}{{\mathbf Z}}

 \def\g{{\mathfrak{g}}}  \def\a{{\mathfrak{a}}}
 \def\k{{\mathfrak{k}}}  
 \def\p{{\mathfrak{p}}}

 \newcommand{\ve}{{\varepsilon}}

\newcommand{\pa}{{\partial}}

\def\GR{{\Gamma_{\R}}}
\def\GC{{\Gamma_{\C}}}

\newcommand{\la}{{\lambda}}

\newcommand{\bi}[1]{\frac{1}{(4\pi \sqrt{-1})^{#1}}}
\newcommand{\Ad}{{\rm Ad}}
\newcommand{\vr}{{\varrho}}
\newcommand{\sgn}{{\rm sgn}}

\numberwithin{equation}{section}

\allowdisplaybreaks
\begin{document}

\title[Test vectors for the adjoint $L$-function on ${\rm GL}_3$]{Test vectors for the archimedean zeta integrals of the adjoint $L$-function on ${\rm GL}_3$}
\author{Taku ISHII}
\address{Faculty of Global Studies and Sustainability,
Seikei University, 3-3-1 Kichijoji-Kitamachi,
Musashino, Tokyo, 180-8633, Japan}
\email{ishii@gss.seikei.ac.jp}

\renewcommand{\thefootnote}{\fnsymbol{footnote}}

\date{\today}

\begin{abstract}
We give test vectors for the local zeta integrals at the real place in Ginzburg's integral representation of the adjoint $L$-function on $ {\rm GL}_3 $.
For suitable pairs of a Whittaker function at the minimal $K$-type of an irreducible principal series or generalized principal series representation of $ {\rm GL}_3(\R) $ and
an explicit normalized section of a degenerate principal series representation of the exceptional group of type $G_2$,
the zeta integral is equal to the adjoint $L$-factor up to a non-zero constant.
%The normalizing factors of the sections are determined by the intertwining operator.
%The proof relies on a transformation formula for Barnes integrals, which turns the zeta integral into an integral of Rankin-Selberg type for $ {\rm GL}_3 \times {\rm GL}_3 $.
\end{abstract}

\maketitle

%%%%%%%%%%%%%%%%%%%%%%%%%%%%%%%%%%%%%%%
\section{Introduction}
%%%%%%%%%%%%%%%%%%%%%%%%%%%%%%%%%%%%%%%

Let $ \Pi $ be a cuspidal automorphic representation of $ {\rm GL}_3 $ over a number field.
Ginzburg \cite{Gi} found an integral representation of the adjoint $L$-function $ L(s,\Pi,\Ad) $:
a cusp form in $ \Pi $, restricted to $ {\rm SL}_3 $, is integrated against an Eisenstein series on the split exceptional group of type $ G_2 $
induced from a character of the Heisenberg parabolic subgroup.
The global integral unfolds to a product of local zeta integrals $ Z(s,W,f_s) $,
where $ W $ is a Whittaker function for the local component $ \pi $ of $ \Pi $ and
$ f_s $ is a section of the degenerate principal series representation of $ G_2 $ (see \S \ref{subsec:zeta} for the definition).
We normalize the complex parameter $s$ so that the unramified computation in \cite{Gi} reads
\begin{align} \label{eqn:unramified}
 Z(s,W,f_s^*) = L(s,\pi,\Ad), \qquad f_s^* = \zeta_F(s+1) \zeta_F(2s) \zeta_F(3s) f_s
\end{align}
for a nonarchimedean local field $F$ with the local zeta function $ \zeta_F(s) $, an unramified representation $ \pi $
and the normalized spherical vectors $W$ and $f_s$.
Here $ \zeta_F(s+1) \zeta_F(2s) \zeta_F(3s) $ is the normalizing factor of the Eisenstein series.
The archimedean local theory of the zeta integrals was initiated by Tian \cite{Ti}, who proved
the absolute convergence for large $ {\rm Re}(s) $, the meromorphic continuation and a local functional equation.
The aim of this paper is to give test vectors at the real place, that is,
explicit pairs of a Whittaker function $W$ and a normalized section $ f_s^* $ for which $ Z(s,W,f_s^*) $ is a non-zero constant multiple of the $L$-factor $ L(s,\pi,\Ad) $.

To state the result, let $G$ be the split real Lie group of type $G_2$, $K$ a maximal compact subgroup of $G$,
$ K_0 \cong {\rm SO}(3) $ the standard maximal compact subgroup of $ {\rm SL}_3(\R) \subset G $, and
$ P = MU $ the Heisenberg parabolic subgroup of $G$ (\S \ref{subsec:sections}).
The Levi subgroup $M$ is isomorphic to $ {\rm GL}_2(\R) $; we write $ m(p) \in {\rm GL}_2(\R) $ for the Levi component of $ p \in P $.
For $ \ve \in \{0,1\} $ and $ s \in \C $, let $ I_{\ve}(s) $ be the space of smooth functions $f$ on $G$ satisfying
\[
  f(px) = \sgn( \det m(p))^{\ve}\, |\det m(p)|^{s+1} f(x) \qquad (p \in P, \ x \in G).
\]
Thus $ I_{\ve}(s) $ is the degenerate principal series representation induced from the character $ p \mapsto \sgn( \det m(p))^{\ve}\, |\det m(p)|^{s+1} $ of $P$.
The case $ \ve = 1 $ appears in the integral representation of the adjoint $L$-function twisted by a quadratic character (\cite{Hu}, \cite{HZ}).
Let $ w_0 $ be a representative of the reflection with respect to the highest root.
We define the intertwining operator $ M(s) : I_{\ve}(s) \to I_{\ve}(1-s) $ and the function $ n_{\ve}(s) $ by
\begin{align} \label{eqn:def_M}
  (M(s) f)(x) = \int_{U} f(w_0^{-1} u x) \,du, \qquad
  n_{\ve}(s) = \frac{ \GR(s-1+\ve) \GR(2s-1) \GR(3s-2+\ve) }{ \GR(2-s+\ve) \GR(2-2s) \GR(3-3s+\ve) }.
\end{align}
Here $ w_0 $ and the Haar measure $ du $ on $U$ are those given in \S \ref{subsec:intertwining}.

Up to twists by characters of the determinant, which do not affect the zeta integrals,
an irreducible generic representation $ \pi $ of $ {\rm GL}_3(\R) $ is isomorphic to one of the following representations (cf. \cite{HIM}):
\begin{itemize}
\item the principal series representation $ \pi_{(\nu_1,\nu_2,\nu_3),(0,0,0)} $ with $ \nu_1+\nu_2+\nu_3 = 0 $ (spherical case);
\item the principal series representation $ \pi_{(\nu_1,\nu_2,\nu_3),(1,0,0)} $ with $ \nu_1+\nu_2+\nu_3 = 0 $ (non-spherical case);
\item the generalized principal series representation $ \pi_{(\nu_1,\kappa),(\nu_2,\delta)} $ with $ \kappa \ge 2 $ and $ 2\nu_1+\nu_2 = 0 $.
\end{itemize}
Here $ \pi_{(\nu_1,\nu_2,\nu_3),(\delta_1,\delta_2,\delta_3)} $ is induced from the characters $ \chi_{(\nu_i,\delta_i)} = \sgn^{\delta_i} |\cdot|^{\nu_i} $ $ (i=1,2,3) $ of $ {\rm GL}_1(\R) $, and
$ \pi_{(\nu_1,\kappa),(\nu_2,\delta)} $ is induced from the essentially discrete series representation $ D_{(\nu_1,\kappa)} $ of $ {\rm GL}_2(\R) $ and the character $ \chi_{(\nu_2,\delta)} $ of $ {\rm GL}_1(\R) $.
Throughout this paper these induced representations are assumed to be irreducible.
Their minimal $K_0$-types are $ U_0 $, $U_1$ and $ U_\kappa $, respectively, where
$ U_l $ is the irreducible representation of $ K_0 $ of dimension $ 2l+1 $, and
there is a $K_0$-homomorphism $ \varphi $ from $ U_l $ to the Whittaker model $ {\mathcal W}(\pi,\psi) $ of $ \pi $
given by the explicit formulas of \cite{Bu}, \cite{MIO}, \cite{Mi}, \cite{HIM} (Proposition \ref{prop:Whittaker}).
In the spherical case, $ U_0 = \C $ and $ \varphi(1) $ is the $K_0$-invariant Whittaker function.
On the other hand, we define the following sections in \S \ref{subsec:sections}, each of which belongs to a single $K$-type:
\begin{itemize}
\item the $K$-invariant section $ f_s^{\circ} \in I_0(s) $;
\item the sections $ f_{s,u} \in I_0(s) $ $ (u \in U_1) $ in the $K$-type $ V_{(2,1)} = (\Ad, \p_{\C}) $ of dimension $8$;
\item the sections $ f^{(\kappa)}_{s,u} \in I_{\ve}(s) $ $ (u \in U_\kappa, \ \ve \equiv \kappa \bmod 2) $ in the $K$-type $ V_{(\kappa,\kappa)} $ of dimension $ 2\kappa+1 $;
\item the sections $ f^{(\kappa,\kappa-1)}_{s,u} \in I_{\ve}(s) $ $ (u \in U_\kappa, \ \kappa \ge 2, \ \ve \equiv \kappa-1 \bmod 2) $ in the $K$-type $ V_{(\kappa,\kappa-1)} $ of dimension $ 4\kappa $.
\end{itemize}
We define the normalized sections by
\begin{align*}
  f_s^{\circ *} & = \GR(s+1) \GR(2s) \GR(3s) \, f_s^{\circ}, \\
  f_{s,u}^{*} & = \GR(s+3) \GR(2s) \GR(3s) \, f_{s,u}, \\
  f_{s,u}^{(\kappa)*} & = \GR(s+\kappa+1) \GR(2s) \GR(3s+\kappa) \, f_{s,u}^{(\kappa)}, \\
  f_{s,u}^{(\kappa,\kappa-1)*} & = \GR(s+\kappa) \GR(2s) \GR(3s+\kappa+1) \, f_{s,u}^{(\kappa,\kappa-1)}.
\end{align*}
Our main theorem is the following, where $ L(s,\pi,\Ad) $ is the archimedean $L$-factor (see (\ref{eqn:L_ps}), (\ref{eqn:L_gps})) and
$ B_l $ is the $K_0$-invariant bilinear form on $ U_l $ normalized as in \S \ref{subsec:rep_K}.

\begin{thm} \label{thm:test}
{\rm (i)} Let $ \pi = \pi_{(\nu_1,\nu_2,\nu_3),(0,0,0)} $ with $ \nu_1+\nu_2+\nu_3 = 0 $. Then we have
\[
  Z(s,\varphi(1),f_s^{\circ *}) = \frac{1}{4} \, L(s,\pi,\Ad).
\]
{\rm (ii)} Let $ \pi = \pi_{(\nu_1,\nu_2,\nu_3),(1,0,0)} $ with $ \nu_1+\nu_2+\nu_3 = 0 $. For $ u,u' \in U_1 $, we have
\[
  Z(s,\varphi(u), f_{s,u'}^*) = \frac{ B_1(u,u') }{6} \, L(s,\pi,\Ad).
\]
{\rm (iii)} Let $ \pi = \pi_{(\nu_1,\kappa),(\nu_2,\delta)} $ with $ \kappa \ge 2 $ and $ 2\nu_1+\nu_2 = 0 $. For $ u,u' \in U_\kappa $, we have
\[
  Z(s,\varphi(u), f^{(\kappa)*}_{s,u'}) = \frac{ (-\sqrt{-1})^\kappa B_\kappa(u,u') }{4(2\kappa+1)} \, L(s,\pi,\Ad).
\]
{\rm (iv)} Let $ \pi = \pi_{(\nu_1,\kappa),(\nu_2,\delta)} $ with $ \kappa \ge 2 $ and $ 2\nu_1+\nu_2 = 0 $. For $ u,u' \in U_\kappa $, we have
\[
  Z(s,\varphi(u), f^{(\kappa,\kappa-1)*}_{s,u'}) = \frac{ (-\sqrt{-1})^{\kappa-1} B_\kappa(u,u') }{8(2\kappa+1)} \, L(s,\pi,\Ad).
\]
{\rm (v)} Every normalized section $ f_s^* \in I_{\ve}(s) $ above satisfies
\[
   M(s) f_s^{*} = n_{\ve}(s) f_{1-s}^*.
\]
Consequently, for the pairs $ (W,f_s^*) $ in {\rm (i), (ii), (iii), (iv)}, we have
\[
  \frac{ Z(1-s,W,M(s)f_s^*) }{ L(1-s,\pi,\Ad) } = n_{\ve}(s) \, \frac{ Z(s,W,f_s^*) }{ L(s,\pi,\Ad) }.
\]
\end{thm}

The assertions (i)--(iv) are the exact analogues of (\ref{eqn:unramified}).
Since the bilinear forms $ B_l $ are non-degenerate, the constants in (ii), (iii) and (iv) are non-zero for suitable pairs $ (u,u') $.
The assertion (v) means that the products of Gamma functions in the definition of the normalized sections, which vary with the $K$-types, are the normalizing factors in the same sense as in the unramified case:
the factor $ n_{\ve}(s) $ does not depend on the $K$-type, and $ n_0(s) $ is the archimedean counterpart of the factor
$ \zeta_F(s-1) \zeta_F(2s-1) \zeta_F(3s-2) / ( \zeta_F(2-s) \zeta_F(2-2s) \zeta_F(3-3s) ) $, by which $ M(s) $ maps $ f_s^* $ to $ f_{1-s}^* $ in the situation of (\ref{eqn:unramified}) (\cite{La}).
For the generalized principal series $ \pi_{(\nu_1,\kappa),(\nu_2,\delta)} $ we obtain test vectors both in $ I_0(s) $ and in $ I_1(s) $:
in $ I_0(s) $ they belong to the $K$-type $ V_{(\kappa,\kappa)} $ if $\kappa$ is even, and to $ V_{(\kappa,\kappa-1)} $ if $\kappa$ is odd.
The latter is necessary because $ V_{(\kappa,\kappa)} $ does not occur in $ I_0(s) $ for odd $\kappa$.
The test vectors in $ I_1(s) $ concern the zeta integral for the adjoint $L$-function twisted by a character whose archimedean component is $ \sgn $, and
the corresponding $L$-factor $ L(s,\pi_{(\nu_1,\kappa),(\nu_2,\delta)},\Ad \times \sgn) $ coincides with $ L(s,\pi_{(\nu_1,\kappa),(\nu_2,\delta)},\Ad) $:
the adjoint parameter of $ \pi_{(\nu_1,\kappa),(\nu_2,\delta)} $ is the sum of $ 1 $, $ \sgn $ and three two-dimensional representations of the Weil group,
and the twist by $ \sgn $ interchanges the first two and preserves the others.

Theorem \ref{thm:test} (v) also determines the local gamma factor of Tian \cite{Ti} in the untwisted case $ \ve = 0 $.
By the uniqueness theorem \cite[Theorem 1.7]{Ti}, there is a meromorphic function $ \Gamma(s',\pi,\Ad,\psi) $ such that
$ Z(1-s,W,M(s)f_s) = \Gamma(s',\pi,\Ad,\psi) \, Z(s,W,f_s) $ for all $ W \in {\mathcal W}(\pi,\psi) $ and $ f_s \in I_0(s) $,
where $ s' $ is the parameter of \cite{Ti} and $ s = 3s'-1 $.
Here the theorem of \cite{Ti} assumes that the central character is trivial, and we apply it to a twist of $ \pi $ by a character of the determinant,
which changes neither the restrictions of the Whittaker functions to $ {\rm SL}_3(\R) $ nor the adjoint $L$-factor.
Hence {\rm (v)} implies that, with the representative $ w_0 $ and the Haar measure $ du $ fixed in (\ref{eqn:def_M}) and \S \ref{subsec:intertwining}, the gamma factor is given by
\[
  \Gamma(s',\pi,\Ad,\psi) = n_0(s) \, \frac{ L(1-s,\pi,\Ad) }{ L(s,\pi,\Ad) }
\]
for the representations $ \pi $ above.

Let us explain the idea of the proof. By the explicit formulas of Whittaker functions, the zeta integrals are written as sums of Barnes integrals (Proposition \ref{prop:zeta_Barnes}).
Our main tool is a transformation formula (Proposition \ref{thm:transfer}; see also the proof of Theorem \ref{thm:ns}), which rewrites these integrals as integrals of the same shape as the archimedean Rankin-Selberg integral for $ {\rm GL}_3 \times {\rm GL}_3 $;
the latter are evaluated by the formula of Stade \cite{St}.
This is the archimedean shadow of the identity $ L(s,\pi \times \widetilde{\pi}) = \zeta(s) L(s,\pi,\Ad) $.
The case (iv) does not require a new identity of Barnes integrals:
the restriction of $ f^{(\kappa,\kappa-1)}_{s,u} $ to $K$ is a sum of products of a function in the $K$-type $ V_{(2,1)} $ and a function in the $K$-type $ V_{(\kappa-2,\kappa-2)} $, and
this product structure reduces (iv) to the identity for (iii) with $\kappa$ and $s$ replaced by $ \kappa-2 $ and $ s+1 $ (\S \ref{subsec:kk1}).
To prove (v) we factorize $ M(s) $ into five intertwining operators of rank one.
For the $K$-types $ V_{(\kappa,\kappa)} $, on which $K$ acts through a homomorphism $ K \to {\rm SO}(3) $, the rank-one operators satisfy a braid relation of type $ A_2 $, which
allows us to compute their composite in closed form (Proposition \ref{prop:c_kk}).
For the $K$-types $ V_{(\kappa,\kappa-1)} $ we use 
% the fact that $ M(s) $ commutes with the action of the Lie algebra of $G$, together with
the formula of Frahm, van Haastrecht, Weiske and Zhang \cite{FHWZ} for this action on the $K$-types of $ I_{\ve}(s) $ (Proposition \ref{prop:c_kk1}).

This paper is organized as follows. In \S 2 we collect the formulas for Barnes integrals and prove the transformation formula.
In \S 3 we recall the realization of $G$ and the representations of its maximal compact subgroup, define the sections and express the zeta integrals in terms of Barnes integrals, which are evaluated in \S 4.
In \S 5 we compute the intertwining operator on our sections and prove Theorem \ref{thm:test}.

\medskip

\noindent
{\bf Notation.}
We put $ \Gamma_{\R}(s) = \pi^{-s/2} \Gamma(s/2) $ and $ \Gamma_{\C} (s) = 2(2\pi)^{-s} \Gamma(s) = \GR(s) \GR(s+1) $, and frequently use the identities
\begin{align} \label{eqn:Gamma_shift}
   \GR(s+2) = \frac{s}{2\pi} \GR(s), \qquad \GC(s+1) = \frac{s}{2\pi} \GC(s).
\end{align}
For $ z \in \C $ and $ n \in \Z_{\ge 0} $, $ (z)_n = z(z+1) \cdots (z+n-1) $ is the Pochhammer symbol.
For $ \mu = (\mu_1,\mu_2,\mu_3) \in \C^3 $ we put $ |\mu| = \mu_1+\mu_2+\mu_3 $, and $ \mu+c = (\mu_1+c, \mu_2+c,\mu_3+c) $ for $ c \in \C $.
We take the additive character $ \psi = \psi_{\R} $ of $ \R $ by $ \psi_{\R}(x) = \exp (2\pi \sqrt{-1} x) $.

\section*{Statement of AI use}

The author acknowledges that the idea for the use of the section $ f_{s,u}^{(\kappa,\kappa-1)} $ and 
the application of the result in \cite{FHWZ} originated from a suggestion by ChatGPT (OpenAI, GPT-6). 
The author takes full responsibility for the content of the paper.

%%%%%%%%%%%%%%%%%%%%%%%%%%%%%%%%%%%%%%%
\section{Barnes integrals}
%%%%%%%%%%%%%%%%%%%%%%%%%%%%%%%%%%%%%%%

In this section $ a,b,c, \dotsc \in \C $ and the path $\int_z $ of integration means
a vertical line, indented if necessary, that separates the increasing and decreasing sequences of poles.
All the identities below are identities of meromorphic functions of the parameters.
In the applications in \S 3 and \S 4, they are used for $ {\rm Re}(s) $ sufficiently large,
where the paths can be taken to be straight vertical lines on which the arguments of all the Gamma factors in the numerators have positive real parts.
The formulas in \S \ref{subsec:Barnes} and \S \ref{subsec:I_2} are also valid if $ \GR $ is replaced by $ \GC $.

\subsection{Barnes' lemmas} \label{subsec:Barnes}
\begin{lem} \label{1st} {\rm (Barnes' first lemma \cite[(4.2.1.4)]{Sl})}
We have
\begin{align*}
& \frac{1}{4\pi \sqrt{-1}} \int_z \GR(z+a) \GR(z+b) \GR(-z+c) \GR(-z+d) \,dz
\\
&  = \frac{\GR(a+c)\GR(a+d) \GR(b+c) \GR(b+d)}{\GR(a+b+c+d)}.
\end{align*}
\end{lem}

Let
\begin{align*}
 I_1(a,b,c; d,e;f)
& = \frac{1}{4\pi \sqrt{-1}} \int_z \frac{ \GR(z+a) \GR(z+b) \GR(z+c)
    \GR(-z+d) \GR(-z+e)}{\GR (z+f) } \,dz.
\end{align*}

\begin{lem} \label{int1} {\rm (\cite[Lemma 1.2]{IS})}
{\rm (i)}
We have
\begin{align*}
I_1(a,b, c; d,e;f)
& = \frac{ \GR(a+d) \GR(a+e)}{\GR(f-b) \GR(f-c)} \cdot
     I_1( d,e,f-b-c ; b,c; a+d+e).
\end{align*}
{\rm (ii)} {\rm (Barnes' second lemma \cite[(4.2.2.2)]{Sl})}
If $ a+b+c+d+e= f $, then we have
\begin{align*}
I_1(a,b,c; d,e;f)
& = \frac{\GR(a+d)\GR(a+e) \GR(b+d)\GR(b+e)
     \GR(c+d)\GR(c+e)}{\GR(a+b+d+e)  \GR(b+c+d+e) \GR(c+a+d+e)}.
\end{align*}
\end{lem}

%%%%%%%%%%%%%%%%%%%%%%%%%%%%%%%%%%%
\subsection{The integrals $ I(a,b,c,d; \alpha,\beta,\gamma,\delta) $ and $ I_2(a,b,c,d; \alpha,\beta,\gamma,\delta) $}
\label{subsec:I_2}

The next formula is due to Stade \cite{St} (see also \cite[Lemma 1.4]{IS}).

\begin{lem} \label{4th} {\rm (\cite[Lemma 2.1]{St})}
Let
$ I(a,b,c,d; \alpha,\beta,\gamma,\delta) $ be the Barnes integral
$$
 \frac{1}{4\pi \sqrt{-1}} \int_z \frac{\GR (z+a)\GR (z+b) \GR (z+c)
  \GR (-z+\alpha) \GR (-z+\beta) \GR (-z+\gamma)}{ \GR (z+d) \GR (-z+\delta) } \,dz.
$$
If $ a+b +c + \alpha + \beta + \gamma = d +\delta $, then we have
\begin{align*}
I(a,b,c,d; \alpha,\beta,\gamma,\delta)
&  =\frac{ \GR(a+\gamma)\GR(b+\gamma) \GR(\alpha+c ) \GR(\beta+c) }{
 \GR(d-a)\GR(d-b) \GR(\delta-\alpha) \GR(\delta-\beta)} \\
& \times I(a,b,\delta-\alpha-\beta,a+b+\gamma; \alpha,\beta,d-a-b, \alpha+\beta+c) .
\end{align*}
\end{lem}

The following formula is a consequence of Lemma \ref{4th}; see \cite{IS} for the proof, where our integrals $ I $ and $ I_2 $ are denoted by $ I_3 $ and $ I_4 $, respectively.

\begin{lem} \label{lem:I_2} {\rm (\cite[Lemma 1.5]{IS})}
Let
$ I_2(a,b,c,d; \alpha,\beta,\gamma,\delta) $ be the Barnes integral
$$
 \frac{1}{4\pi \sqrt{-1}} \int_z \frac{\GR (z+a)\GR (z+b) \GR (2z+c)
  \GR (-z+\alpha) \GR (-z+\beta) \GR (-z+\gamma)}{ \GR (2z+d) \GR (-z+\delta) } \,dz.
$$
If $ a+b +c + \alpha + \beta + \gamma = d +\delta $, then we have
\begin{align*}
&  I_2(a,b,c,d; \alpha,\beta,\gamma,\delta) \\
& = \frac{\GR(a+\gamma) }{ \GR(d-c) \GR(d-a-b) \GR(\delta-\alpha) \GR(\delta-\beta) }
\\
& \times   \frac{1}{(4\pi \sqrt{-1})^2} \int_{x,y}
     \GR(x+b) \GR(x+c+\gamma)\GR(-x+\alpha ) \GR(-x+\beta) \GR(x+y+c)\\
& \times
 \frac{ \GR(y+a) \GR(y+\delta-\alpha-\beta)
  \GR(-y+\alpha) \GR(-y+\beta) \GR(-x-y+d-a-b-c)  }
 {\GR(x+y+a+c+\gamma) \GR(-x-y+\alpha+\beta)}\,dx dy.
\end{align*}
\end{lem}

%%%%%%%%%%%%%%%%%%%%%%%%%%%%%%%%%%%
\subsection{Integrals of Rankin-Selberg type} \label{subsec:RS}

For $ \mu = (\mu_1,\mu_2,\mu_3) \in \C^3 $ and $ \la \in \C $ we put
$ \mu^{\vee} = (\mu_1^{\vee}, \mu_2^{\vee},\mu_3^{\vee}) $ with $ \mu_i^{\vee} = \la - \mu_i $, and
\begin{align} \label{eqn:def_V}
 V_{\mu,\la} (s_1,s_2) = \frac{ \prod_{i=1}^3 \GR(s_1+\mu_i) \GR(s_2+\mu_i^{\vee}) }{ \GR(s_1+s_2+\la) }.
\end{align}
We have $ V_{\mu,\la}(s_1,s_2) = V_{\mu^{\vee},\la}(s_2,s_1) $.
When $ \la = 0 $ and $ |\mu| = 0 $, the function $ V_{\mu,0} $ is the Mellin transform $ V_{\mu} $ of the class one Whittaker function on $ {\rm GL}_3(\R) $
(\cite{Bu}, see Proposition \ref{prop:Whittaker} (i)).

For functions $ V $, $V'$ of two variables and a polynomial $ h $ of one variable, we consider the integral
\begin{align} \label{eqn:def_R}
 R(V,V';h) = \bi{2} \int_{w,x} h(w) V(w,x) V'(s-x,2s-w) \,dw dx,
\end{align}
and we write $ R(V,V') = R(V,V';1) $. They depend on $s$, which is suppressed in the notation.
The next proposition is the formula of Stade \cite{St} for the archimedean Rankin-Selberg integral on $ {\rm GL}_3 \times {\rm GL}_3 $, written in terms of Barnes integrals.

\begin{prop} \label{prop:RS} {\rm (\cite[Theorem 1.1]{St})}
Let $ \mu,\mu' \in \C^3 $ and $ \la,\la' \in \C $. If $ |\mu^{\vee}| + |\mu'| = \la+\la' $, then we have
\begin{align*}
 R(V_{\mu,\la}, V_{\mu',\la'}) = \frac{ \prod_{i=1}^3 \prod_{j=1}^3 \GR(s+ \mu_i^{\vee}+\mu_j') }{ \GR(3s+\la+\la')}.
\end{align*}
\end{prop}

\bpf
If $ \la = \la' = 0 $ and $ |\mu| = |\mu'| = 0 $, then $ \GR(3s) R(V_{\mu,0}, V_{\mu',0}) $ is the archimedean Rankin-Selberg integral
for the class one principal series representations of $ {\rm GL}_3(\R) $ with parameters $ -\mu $ and $ \mu' $, and
the assertion is the formula of \cite{St}.
The general case is reduced to this case by a translation of the variables.
We put $ p = |\mu|/3 $, $ p' = |\mu'|/3 $, $ \nu = (\mu_1-p,\mu_2-p,\mu_3-p) $ and $ \nu' = (\mu_1'-p',\mu_2'-p',\mu_3'-p') $, so that $ |\nu| = |\nu'| = 0 $.
By (\ref{eqn:def_V}) we have
\[
  V_{\mu,\la}(w,x) = V_{\nu,0}(W,X), \qquad V_{\mu',\la'}(s-x,2s-w) = V_{\nu',0}(S-X,2S-W)
\]
with $ W = w+p $, $ X = x+\la-p $ and $ S = s+\la-p+p' $;
for the second formula we used $ \la' = 2\la-3p+3p' $, which is equivalent to the assumption $ |\mu^{\vee}| + |\mu'| = \la+\la' $.
Hence $ R(V_{\mu,\la}, V_{\mu',\la'}) $ is equal to $ R(V_{\nu,0}, V_{\nu',0}) $ with $s$ replaced by $S$, and
the assertion follows from $ S-\nu_i+\nu_j' = s+\mu_i^{\vee}+\mu_j' $ and $ 3S = 3s+\la+\la' $.
\epf

%%%%%%%%%%%%%%%%%%%%%%%%%%%%%%%%%%%
\subsection{The transformation formula} \label{subsec:transfer}

For a function $V$ of two variables, $ c_1,c_2,c_3,c_4 \in \C $ and a polynomial $h$ of one variable, we put
\begin{align} \label{eqn:def_J}
\begin{split}
 J(V; c_1,c_2; c_3,c_4; h)
& = \bi{3} \int_{s_1,s_2,w} h(w) V(s_1,s_2) \GR(s-s_1-s_2+c_1)
\\
& \times \GR(w-s_1) \GR(s+w-2s_2+c_4-c_2)
\\
& \times \frac{ \GR(2s-w-s_2+c_2) \GR(3s-w-2s_1+c_3) }{ \GR(4s-2s_1-2s_2+c_3+c_4-c_2) } \,ds_1 ds_2 dw,
\end{split}
\end{align}
and $ J(V;c_1,c_2;c_3,c_4) = J(V;c_1,c_2;c_3,c_4;1) $.
When $ h=1$, Barnes' first lemma for $ \int_w $ implies
\begin{align} \label{eqn:J_2fold}
\begin{split}
 J(V; c_1,c_2; c_3,c_4)
& = \bi{2} \int_{s_1,s_2} V(s_1,s_2) \GR(s-s_1-s_2+c_1)
\\
& \times \frac{ \GR(2s-s_1-s_2+c_2) \GR(3s-3s_1+c_3) \GR(3s-3s_2+c_4) }{ \GR(6s-3s_1-3s_2+c_3+c_4)} \,ds_1ds_2.
\end{split}
\end{align}

\begin{prop} \label{thm:transfer}
Let $ \mu \in \C^3 $ and $ \la, c_1,c_2 \in \C $. We put
\[
  c_3 = c_1+c_2+2\la - |\mu|, \qquad c_4 = c_1+c_2+|\mu| - \la.
\]
Then, for any polynomial $h$, we have
\begin{align*}
 J(V_{\mu,\la}; c_1,c_2;c_3,c_4;h)
  = \frac{1}{ \GR(s+\la+c_1) \GR(2s+\la+c_2) } \, R(V_{\mu,\la}, V_{\mu+c_1, \la+c_1+c_2}; h).
\end{align*}
\end{prop}

\bpf
Note that $ c_3+c_4-c_2 = 2c_1+c_2+\la $.
In the integral (\ref{eqn:def_J}) with $ V= V_{\mu,\la} $, we first carry out the integration over $s_2$.
By the substitution $ s_2 \to -s_2 $ it is the integral $ I_2(a,b,c,d;\alpha,\beta,\gamma,\delta) $ with
\begin{align*}
 (a,b,c,d) & = (2s-w+c_2,  \, s-s_1+c_1, \, s+w+c_4-c_2,  \, 4s-2s_1+2c_1+c_2+\la), \\
 (\alpha, \beta, \gamma, \delta) & = (\mu_1^{\vee},  \, \mu_2^{\vee},  \, \mu_3^{\vee},  \, s_1+\la),
\end{align*}
which satisfies the condition $ a+b +c + \alpha + \beta + \gamma = d +\delta $ of Lemma \ref{lem:I_2}. Hence
\begin{align*}
& J(V_{\mu,\la}; c_1,c_2;c_3,c_4;h) \\
& = \bi{4} \int_{s_1,w,x,y} h(w) \,
  \frac{ \GR(w-s_1) \GR(s_1+\mu_3) \GR(2s-w+c_2+\mu_3^{\vee})}{ \GR(s+w-s_1+\la+c_1) }
\\
& \times \GR(x+s-s_1+c_1) \GR(x+s+w+c_4-c_2+\mu_3^{\vee}) \GR(-x+\mu_1^{\vee}) \GR(-x+\mu_2^{\vee})
\\
& \times \GR(x+y+s+w+c_4-c_2) \GR(y+2s-w+c_2) \GR(y+s_1+\mu_1+\mu_2-\la)
\\
& \times \frac{ \GR(-y+\mu_1^{\vee}) \GR(-y+\mu_2^{\vee}) \GR(-x-y-s_1+|\mu^{\vee}|-\la)}{
   \GR(x+y+3s+c_4+\mu_3^{\vee}) \GR(-x-y+\mu_1^{\vee}+\mu_2^{\vee})} \, ds_1 dw dx dy.
\end{align*}
Barnes' second lemma is applicable to $ \int_{s_1} $, and we get
\begin{align*}
& J(V_{\mu,\la}; c_1,c_2;c_3,c_4;h) \\
& = \frac{1}{\GR(s+\la+c_1)} \cdot \bi{3} \int_{w,x,y} h(w) \GR(w+\mu_3) \GR(2s-w+c_2+\mu_3^{\vee})
\\
& \times  \frac{ \GR(x+s+w+c_4-c_2+\mu_3^{\vee}) \GR(x+s+c_1+\mu_3) \prod_{i=1}^3 \GR(-x+\mu_i^{\vee}) }{ \GR(w-x+\la) }
\\
& \times \GR(y+2s-w+c_2) \GR(w+y+\mu_1+\mu_2-\la) \GR(x+y+s+c_1+\mu_1+\mu_2-\la)
\\
& \times \frac{ \GR(-y+\mu_1^{\vee}) \GR(-y+\mu_2^{\vee}) }{ \GR(x+y+3s+c_4+\mu_3^{\vee}) } \, dw dx dy.
\end{align*}
Finally, Barnes' second lemma for $ \int_{y} $ and the substitution $ x \to -x $ complete the proof.
Note that the variable $w$ plays the role of a parameter in the three integrations above;
this is the reason why the factor $ h(w) $ is allowed.
\epf

\begin{crl} \label{crl:transfer}
For $ \mu \in \C^3 $ and $ \la,c_1 \in \C $, we have
\begin{align*}
 & J(V_{\mu,\la}; c_1,\la+2c_1; 3c_1+3\la-|\mu|, 3c_1+|\mu|)
\\
& = \frac{ \prod_{i=1}^3 \prod_{j=1}^3 \GR(s+\la+c_1-\mu_i+\mu_j)}{ \GR(s+\la+c_1) \GR(2s+2\la+2c_1) \GR(3s+3\la+3c_1)}.
\end{align*}
\end{crl}

\bpf
We apply Proposition \ref{thm:transfer} with $ c_2 = \la+2c_1 $ and $ h=1 $.
Then Proposition \ref{prop:RS} is applicable to the right hand side, because $ |\mu^{\vee}| + |\mu+c_1| = 3\la+3c_1 = \la + (\la+c_1+c_2) $.
\epf

%%%%%%%%%%%%%%%%%%%%%%%%%%%%%%%%%%%
\subsection{Elementary identities} \label{subsec:elementary}

We collect elementary identities used in \S 4.

\begin{lem} \label{lem:elementary}
Let $N$ be a non-negative integer.
\begin{enumerate}
\item
$ \displaystyle (X+Y)_N = \sum_{i=0}^N \binom{N}{i} (X)_{N-i} (Y)_i $.
\item
$ \displaystyle \frac{ \GR(X) \GR(Y) }{ \GR(X+Y) } = \sum_{i=0}^N \binom{N}{i} \frac{ \GR(X+2N-2i) \GR(Y+2i) }{ \GR(X+Y+2N) } $.
\item
$ \displaystyle (X+2Y)_N = \sum_{i+j+2k = N} \frac{N!}{i! \, j! \, k!} (-1)^k 2^j (X)_i (Y)_{j+k} $.
\item
$ \displaystyle \frac{\GC(X)}{ \GR(X+1-N) } = \sum_{i+2j = N} \frac{N!}{i! \, j!} \Bigl( - \frac{1}{4\pi} \Bigr)^j \GR(X+i) $.
\end{enumerate}
Here the indices in the sums in {\rm (iii)} and {\rm (iv)} are non-negative integers.
\end{lem}

\bpf
(i) This is well known.

\noindent
(ii) Since $ \GR(X+2r) = \pi^{-r} (X/2)_r \, \GR(X) $ for $ r \in \Z_{\ge 0} $, this is the formula {\rm (i)} with $ (X,Y) $ replaced by $ (X/2,Y/2) $.

\noindent
(iii) By (i) we have $ (X+2Y)_N = \sum_{i=0}^N \binom{N}{i} (X)_i (2Y)_{N-i} $, and hence it suffices to show the case $ X = 0 $, that is,
\begin{align} \label{eqn:2Y}
  (2Y)_N = \sum_{j+2k=N} \frac{N!}{j! \, k!} (-1)^k 2^j (Y)_{j+k}.
\end{align}
We write $ N = 2m+\epsilon $ with $ m \in \Z_{\ge 0} $ and $ \epsilon \in \{0,1\} $. Then $ (2Y)_N = 2^N (Y)_{m+\epsilon} (Y+\frac12)_m $, and (i) implies
\[
  (Y+\tfrac12)_m = \sum_{k=0}^m \binom{m}{k} (Y+m+\epsilon)_{m-k} \, (\tfrac12-m-\epsilon)_k.
\]
Since
\[
  (Y)_{m+\epsilon} (Y+m+\epsilon)_{m-k} = (Y)_{N-k}, \qquad \binom{m}{k} (\tfrac12-m-\epsilon)_k = \Bigl( -\frac14 \Bigr)^k \frac{N!}{k! \, (N-2k)!},
\]
we get (\ref{eqn:2Y}), where $ j = N-2k $.

\noindent
(iv) If $ i+2j = N $, then $ \GR(X+i) = \pi^{-i-j} \bigl( \frac{X-N}{2} \bigr)_{i+j} \GR(X-N) $ by the formula in the proof of (ii).
Hence, by (\ref{eqn:2Y}) with $Y$ replaced by $ (X-N)/2 $, the right hand side of (iv) is equal to
\[
  \pi^{-N} \, \GR(X-N) \sum_{i+2j=N} \frac{N!}{i! \, j!} \Bigl( -\frac14 \Bigr)^j \Bigl( \frac{X-N}{2} \Bigr)_{i+j} = (2\pi)^{-N} (X-N)_N \, \GR(X-N).
\]
This is equal to the left hand side, since $ \GC(X) = (2\pi)^{-N} (X-N)_N \, \GR(X-N) \GR(X-N+1) $ by (\ref{eqn:Gamma_shift}).
\epf

%%%%%%%%%%%%%%%%%%%%%%%%%%%%%%%%%%%%%%%%%%%%%%%%%%%
\section{Ginzburg's zeta integrals}
%%%%%%%%%%%%%%%%%%%%%%%%%%%%%%%%%%%%%%%%%%%%%%%%%%%

\subsection{The group $G$} \label{subsec:G}

Let $ J_n $ be the anti-diagonal matrix of size $n$ whose anti-diagonal entries are $1$.
For $ A = (a_{ij}) \in M_3(\R) $ and column vectors $ b = {}^t(b_1,b_2,b_3) $, $ c = {}^t(c_1,c_2,c_3) \in \R^3 $, we put
\[
 M(A,b,c) = \begin{pmatrix}
   a_{11} & a_{12} & a_{13} & -\sqrt{2} b_1 & c_2 & -c_3 & 0 \\
   a_{21} & a_{22} & a_{23} & -\sqrt{2} b_2 & -c_1 & 0 & c_3 \\
   a_{31} & a_{32} & a_{33} & -\sqrt{2} b_3 & 0 & c_1 & -c_2 \\
   \sqrt{2} c_1 & \sqrt{2} c_2 & \sqrt{2} c_3 & 0 & \sqrt{2} b_3 & \sqrt{2} b_2 & \sqrt{2} b_1 \\
   -b_2 & b_1 & 0 & -\sqrt{2} c_3 & -a_{33} & -a_{23} & -a_{13} \\
   b_3 & 0 & -b_1 & -\sqrt{2} c_2 & -a_{32} & -a_{22} & -a_{12} \\
   0 & -b_3 & b_2 & -\sqrt{2} c_1 & -a_{31} & -a_{21} & -a_{11} \end{pmatrix}.
\]
Then
\[
  \g = \{ M(A,b,c) \mid A \in \mathfrak{sl}_3(\R), \ b,c \in \R^3 \}
\]
is a Lie subalgebra of $ \mathfrak{so}(J_7) = \{ X \in M_7(\R) \mid {}^t X J_7 + J_7 X = 0 \} $ of dimension $14$.
Let $G$ be the connected Lie subgroup of $ {\rm SO}(J_7) $ with Lie algebra $\g$.
The restricted root decomposition below shows that $\g$ is the split real Lie algebra of type $G_2$.
We define an embedding $ \iota: {\rm SL}_3(\R) \hookrightarrow G $ by
\[
  \iota(g) = \begin{pmatrix} g & & \\ & 1 & \\ & & J_3  {}^tg^{-1} J_3 \end{pmatrix},
\]
whose differential is $ A \mapsto M(A,0,0) $. We often identify $ g \in {\rm SL}_3(\R) $ with $ \iota(g) $.

Since $ {}^t M(A,b,c) = M({}^t A,-c,-b) $, the group $G$ is stable under the Cartan involution $ g \mapsto {}^t g^{-1} $, and
$ K = G \cap {\rm O}(7) $ is a maximal compact subgroup of $G$, which is isomorphic to $ {\rm SO}(4) $.
The corresponding Cartan decomposition is $ \g = \k \oplus \p $ with
\[
 \k = \{ M(A,b,b) \mid {}^tA=-A, \ b \in \R^3 \}, \qquad  \p = \{ M(A,b,-b) \mid  A \in \mathfrak{sl}_3(\R), \ {}^tA =A,  \ b\in \R^3 \}.
\]
We put $ K_0 = \iota({\rm SO}(3)) \subset K $.

Let $ \a = \{ H(h_1,h_2,h_3) = M( {\rm diag}(h_1,h_2,h_3),0,0) \mid h_1+h_2+h_3 = 0 \} $.
We denote by $ E_{ij} $ the matrix unit of size $3$ and by $ \{ e_1,e_2,e_3 \} $ the standard basis of $ \R^3 $.
Then $ M(E_{ij},0,0) $ $(i \neq j)$, $ M(0,e_i,0) $ and $ M(0,0,e_i) $ are root vectors for the roots
$ h_i - h_j $, $ h_i $ and $ -h_i $, respectively.
We take the simple roots $ \alpha_1 = h_2 $ (short) and $ \alpha_2 = h_1-h_2 $ (long). The positive roots are
\[
  \alpha_1 = h_2, \ \  \alpha_2 = h_1-h_2,  \ \ \alpha_1+\alpha_2 = h_1, \ \ 2\alpha_1+\alpha_2 = -h_3, \ \ 3\alpha_1+\alpha_2 = h_2-h_3, \ \ 3\alpha_1+2\alpha_2 = h_1-h_3.
\]
We denote by $ \g_{\alpha} $ the root space for a root $ \alpha $, fix the root vectors
\begin{gather*}
  E_{\alpha_1} = M(0,e_2,0), \qquad E_{-\alpha_1} = -M(0,0,e_2), \\
  E_{\alpha_2} = M(E_{12},0,0), \qquad E_{-\alpha_2} = M(E_{21},0,0), \qquad E_{-(\alpha_1+\alpha_2)} = M(0,0,e_1),
\end{gather*}
and write $ \chi_{\alpha}(t) = \exp( t E_{\alpha})  $ for $ t \in \R $.
For example, $ \chi_{\alpha_2}(z) = \iota \Bigl( \begin{pmatrix} 1&z&0 \\ 0&1&0 \\ 0&0&1 \end{pmatrix} \Bigr) $ and
\begin{align} \label{eqn:unipotent}
 \chi_{-\alpha_2}(x) \chi_{-(\alpha_1+\alpha_2)}(y) = \begin{pmatrix}
  1 & 0 & 0 & 0 & 0 & 0 & 0 \\ x & 1 & 0 & 0 & -y & 0 & 0 \\ 0 & 0 & 1 & 0 & 0 & y & 0 \\ \sqrt{2}y & 0 & 0 & 1 & 0 & 0 & 0 \\
  0 & 0 & 0 & 0 & 1 & 0 & 0 \\ 0 & 0 & 0 & 0 & 0 & 1 & 0 \\ -y^2 & 0 & 0 & -\sqrt{2}y & 0 & -x & 1 \end{pmatrix}.
\end{align}
For $ t_1,t_2>0 $, we set
\[
  a(t_1,t_2) =\iota \bigl( {\rm diag}(t_1t_2, t_1, t_1^{-2} t_2^{-1}) \bigr)
   =  {\rm diag} \Bigl(t_1t_2,  t_1,  \dfrac{1}{t_1^2t_2}, 1,  t_1^2t_2, \dfrac{1}{t_1},  \dfrac{1}{t_1t_2} \Bigr),
\]
so that $ a(t_1,t_2)^{\alpha_1} = t_1 $ and $ a(t_1,t_2)^{\alpha_2} = t_2 $.
In other words, $ a(t_1,t_2) = \exp( (\log t_1) H_1 + (\log t_2) H_2 ) $, where $ \{ H_1,H_2 \} $ is the basis of $ \a $ dual to $ \{ \alpha_1,\alpha_2 \} $:
\[
  H_1 = H(1,1,-2), \qquad H_2 = H(1,0,-1) = {\rm diag}(1,0,-1,0,1,0,-1).
\]
We also put $ w_{\alpha_i} = \chi_{\alpha_i}(1) \chi_{-\alpha_i}(-1) \chi_{\alpha_i}(1) $ for $ i=1,2 $, that is,
\[
w_{\alpha_1} = \exp \bigl( \tfrac{\pi}{2} M(0,e_2,e_2) \bigr) \in K, \qquad
w_{\alpha_2} = \iota \Bigl( \begin{pmatrix} 0&1&0 \\ -1&0&0 \\ 0&0&1 \end{pmatrix} \Bigr) \in K_0.
\]

%%%%%%%%%%%%%%%%%%%%%%%%%%%
\subsection{Representations of $K_0$ and $K$} \label{subsec:rep_K}

We collect the facts on the representations of $ K_0 \cong {\rm SO}(3) $ and $ K \cong {\rm SO}(4) $ which are used in this paper.

\medskip

\noindent
{\it Representations of $ K_0 $.}
For $ \kappa \in \Z_{\ge 0} $, let $ {\mathcal P}_\kappa $ be the space of homogeneous polynomials of degree $\kappa$ in three variables $ z = (z_1,z_2,z_3) $ with complex coefficients, where $ {\mathcal P}_{j} = 0 $ for $ j<0 $, and
\[
   U_\kappa = {\mathcal P}_\kappa/ (z_1^2+z_2^2+z_3^2) {\mathcal P}_{\kappa-2}.
\]
The group $ {\rm SO}(3) $ acts on $ U_\kappa $ by $ (\tau_\kappa(h) u)(z) = u(z h) $, and $ (\tau_\kappa,U_\kappa) $ is
the irreducible representation of $ {\rm SO}(3) $ of dimension $ 2\kappa+1 $, which we regard as a representation of $ K_0 $ via $ \iota $.
We denote by $ u_{(l_1,l_2,l_3)} $ the image of $ z_1^{l_1} z_2^{l_2} z_3^{l_3} $ in $ U_\kappa $ $(l_1+l_2+l_3 = \kappa)$.
For $\kappa=1$, we identify $ u_{(1,0,0)}, u_{(0,1,0)}, u_{(0,0,1)} $ with $ e_1,e_2,e_3 $, so that $ U_1 = \C^3 $ is the standard representation.
For a column vector $ a = {}^t(a_1,a_2,a_3) \in \C^3 $, we denote by $ u_{a,\kappa} $ the image of $ (a_1z_1+a_2z_2+a_3z_3)^\kappa $ in $ U_\kappa $. Then $ \tau_\kappa(h) u_{a,\kappa} = u_{ha,\kappa} $.
Let $ B_\kappa $ be the $ {\rm SO}(3) $-invariant bilinear form on $ U_\kappa $ normalized by
\[
  B_\kappa ( u, u_{a,\kappa} ) = u(a_1,a_2,a_3) \qquad \text{for $ a \in \C^3 $ with $ {}^t a a = 0 $}.
\]
Here the value $ u(a_1,a_2,a_3) $ is well defined for $ u \in U_\kappa $, and the elements $ u_{a,\kappa} $ with $ {}^t a a = 0 $ span $ U_\kappa $.
The form $ B_\kappa $ is symmetric, and for $ \kappa=1 $ we have $ B_1(u,u') = {}^t u u' $.

\medskip

\noindent
{\it Representations of $ K $.}
The group $K$ is isomorphic to $ {\rm SO}(4) \cong ({\rm SU}(2) \times {\rm SU}(2))/\{ \pm 1 \} $.
We define a homomorphism $ \vr : K \to {\rm SO}(3) $ as follows.
The eigenspace of the symmetric matrix $ J_7 $ with the eigenvalue $ -1$ is stable under $K$.
It is three-dimensional with the orthonormal basis $ \{ \xi_i = \frac{1}{\sqrt{2}} (e_i-e_{8-i}) \mid i=1,2,3 \} $, and
$ \vr(k) \in {\rm SO}(3) $ is the matrix of $ k \in K $ on this space with respect to the basis $ \{ \xi_1, \xi_2,\xi_3 \} $.
We have $ \vr( \iota(h)) = h $ for $ h \in {\rm SO}(3) $.
The kernel of $ \vr $ is the image of one of the two factors of $ {\rm SU}(2) \times {\rm SU}(2) $, which we call the second factor of $K$; the image of the other one is called the first factor.

For $ (\la_1,\la_2) \in \Z^2 $ with $ \la_1 \ge |\la_2| $, we denote by $ (\tau_{(\la_1,\la_2)},V_{(\la_1,\la_2)}) $ the irreducible representation of $K$ which is the tensor product of
the irreducible representations of the first and the second factors of dimensions $ \la_1+\la_2+1 $ and $ \la_1-\la_2+1 $, respectively.
Every irreducible representation of $K$ is isomorphic to exactly one of them.
The subgroup $ K_0 $ is conjugate in $K$ to the image of the diagonal subgroup of $ {\rm SU}(2) \times {\rm SU}(2) $, and
the restriction of $ V_{(\la_1,\la_2)} $ to $ K_0 $ is given by the branching rule
\begin{align} \label{eqn:branching}
  V_{(\la_1,\la_2)} |_{K_0} \cong \bigoplus_{l=|\la_2|}^{\la_1} U_l.
\end{align}

In this paper we use the representations $ V_{(\kappa,\kappa)} $, $ V_{(2,1)} $ and $ V_{(\kappa,\kappa-1)} $.
We realize them and fix $K_0$-homomorphisms of $ U_l $ into them as follows.

\medskip

\noindent
(a) For $ \kappa \ge 0 $, we take $ V_{(\kappa,\kappa)} = U_\kappa $ with $ \tau_{(\kappa,\kappa)} = \tau_\kappa \circ \vr $.
Since $ \vr(\iota(h)) = h $, the identity map
\[
   j_\kappa : U_\kappa \to V_{(\kappa,\kappa)}
\]
is an isomorphism of $K_0$-modules.

\medskip

\noindent
(b) We take $ V_{(2,1)} = \p_{\C} = \p \otimes_{\R} \C $ with the adjoint action $ \tau_{(2,1)} = \Ad $; its dimension is $8$.
Let $ {\mathcal S} $ be the space of symmetric matrices of trace $0$ in $ M_3(\C) $. As a $K_0$-module,
\[
  V_{(2,1)} = M({\mathcal S},0,0) \oplus j(U_1), \qquad j(b) = M(0,b,-b) \quad ( b \in \C^3 = U_1 ),
\]
where $ \tau_{(2,1)}(\iota(h)) M(S,0,0) = M(h S \, {}^t h,0,0) $ for $ h \in {\rm SO}(3) $ and $ S \in {\mathcal S} $, and
\[
   j : U_1 \to V_{(2,1)}
\]
is an injective $K_0$-homomorphism.

\medskip

\noindent
(c) Let $ \kappa \ge 2 $. By the Clebsch-Gordan formula, $ V_{(2,1)} \otimes V_{(\kappa-2,\kappa-2)} $ is the direct sum of irreducible $K$-submodules isomorphic to
$ V_{(\kappa-i,\kappa-1-i)} $ $ (0 \le i \le \min \{3,2\kappa-4\}) $, each of which occurs with multiplicity one.
We take $ V_{(\kappa,\kappa-1)} $ to be the submodule for $ i=0 $, and $ \tau_{(\kappa,\kappa-1)} $ is the action of $K$ on it.
For $ \kappa = 2 $, this is the $K$-module in (b), since $ V_{(0,0)} = \C $.

To define a $K_0$-homomorphism of $ U_\kappa $ into $ V_{(\kappa,\kappa-1)} $, we first construct a $K_0$-homomorphism of $ U_\kappa $ into $ V_{(2,1)} \otimes V_{(\kappa-2,\kappa-2)} $.
For $ u \in U_\kappa $ and $ 1 \le i,j \le 3 $, let $ D_{ij}(u) $ be the element of $ U_{\kappa-2} $ such that
\[
   B_{\kappa-2}( D_{ij}(u), u') = B_\kappa( u, z_iz_j u' ) \qquad \text{for all $ u' \in U_{\kappa-2} $}.
\]
We define a linear map $ \widetilde{j}_\kappa : U_\kappa \to V_{(2,1)} \otimes V_{(\kappa-2,\kappa-2)} $ by
\[
  \widetilde{j}_\kappa (u) = \sum_{i,j=1}^3 M(E_{ij},0,0) \otimes j_{\kappa-2}( D_{ij}(u) ).
\]
Here the right hand side belongs to $ M({\mathcal S},0,0) \otimes V_{(\kappa-2,\kappa-2)} $, because the matrix $ (D_{ij}(u))_{i,j} $ is symmetric and
its trace is $0$ by $ (z_1^2+z_2^2+z_3^2) u' = 0 $ in $ U_\kappa $.
If $ a \in \C^3 $ satisfies $ {}^t a a = 0 $, then the normalization of $ B_\kappa $ and $ B_{\kappa-2} $ implies $ D_{ij}( u_{a,\kappa} ) = a_i a_j u_{a,\kappa-2} $, and hence
\begin{align} \label{eqn:j_kappa}
  \widetilde{j}_\kappa( u_{a,\kappa} ) = M( a \, {}^t a,0,0) \otimes j_{\kappa-2} ( u_{a,\kappa-2} ).
\end{align}
Since $ \tau_\kappa(h) u_{a,\kappa} = u_{ha,\kappa} $ for $ h \in {\rm SO}(3) $, the formula (\ref{eqn:j_kappa}) shows that $ \widetilde{j}_\kappa $ is a $K_0$-homomorphism.
It is injective, because $ U_\kappa $ is irreducible and $ \widetilde{j}_\kappa \neq 0 $.
By (\ref{eqn:branching}), the restriction to $ K_0 $ of the submodule of $ V_{(2,1)} \otimes V_{(\kappa-2,\kappa-2)} $ isomorphic to $ V_{(\kappa-i,\kappa-1-i)} $ contains $ U_\kappa $ only if $ i=0 $.
Since the image of $ \widetilde{j}_\kappa $ is isomorphic to $ U_\kappa $ as a $K_0$-module, it is contained in $ V_{(\kappa,\kappa-1)} $.
Hence we can define an injective $K_0$-homomorphism
\[
   j'_\kappa : U_\kappa \to V_{(\kappa,\kappa-1)}
\]
by $ j'_\kappa(u) = \widetilde{j}_\kappa(u) $ $ (u \in U_\kappa) $. For $ \kappa = 2 $, the image of $ j'_2 $ is $ M({\mathcal S},0,0) $.

%%%%%%%%%%%%%%%%%%%%%%%%%%%
\subsection{The Heisenberg parabolic subgroup and the sections} \label{subsec:sections}

For $ g = \begin{pmatrix} a & b \\ c & d \end{pmatrix} \in {\rm GL}_2(\R) $, we put
{\renewcommand{\arraystretch}{1.45}
\[
  \ell(g) = \begin{pmatrix}
   d & 0 & 0 & 0 & -c & 0 & 0 \\
   0 & \frac{a^2}{\det g} & 0 & -\frac{\sqrt{2} ab}{\det g} & 0 & -\frac{b^2}{\det g} & 0 \\
   0 & 0 & \frac{d}{\det g} & 0 & 0 & 0 & \frac{c}{\det g} \\
   0 & -\frac{\sqrt{2} ac}{\det g} & 0 & \frac{ad+bc}{\det g} & 0 & \frac{\sqrt{2} bd}{\det g} & 0 \\
   -b & 0 & 0 & 0 & a & 0 & 0 \\
   0 & -\frac{c^2}{\det g} & 0 & \frac{\sqrt{2} cd}{\det g} & 0 & \frac{d^2}{\det g} & 0 \\
   0 & 0 & \frac{b}{\det g} & 0 & 0 & 0 & \frac{a}{\det g} \end{pmatrix}.
\]
}
Then $ \ell : {\rm GL}_2(\R) \to G $ is an injective homomorphism such that
\begin{gather*}
  \ell \Bigl( \begin{pmatrix} 1 & t \\ 0 & 1 \end{pmatrix} \Bigr) = \exp(t E_{\alpha_1}), \qquad
  \ell \Bigl( \begin{pmatrix} 1 & 0 \\ t & 1 \end{pmatrix} \Bigr) = \exp(t E_{-\alpha_1}), \\
  \ell \Bigl( \begin{pmatrix} a & 0 \\ 0 & d \end{pmatrix} \Bigr) = {\rm diag} \bigl( d, \, a d^{-1}, \, a^{-1}, \, 1, \, a, \, a^{-1} d, \, d^{-1} \bigr).
\end{gather*}
Let $ P = MU $ be the Heisenberg parabolic subgroup of $G$, that is, the standard parabolic subgroup corresponding to $ \{ \alpha_1 \} $, with the Levi subgroup $M$ and the unipotent radical $U$:
\[
   M = \{ \ell(g) \mid g \in {\rm GL}_2(\R) \}, \qquad U = \exp(\mathfrak{u}).
\]
Here the Lie algebras of $M$ and $U$ are
\begin{align*}
  \mathfrak{m} & = \R E_{\alpha_1} \oplus \R E_{-\alpha_1} \oplus \a, \\
  \mathfrak{u} & = \g_{\alpha_2} \oplus \g_{\alpha_1+\alpha_2} \oplus \g_{2\alpha_1+\alpha_2} \oplus \g_{3\alpha_1+\alpha_2} \oplus \g_{3\alpha_1+2\alpha_2},
\end{align*}
respectively. Since $ [\mathfrak{u},\mathfrak{u}] = \g_{3\alpha_1+2\alpha_2} $, the group $U$ is a Heisenberg group of dimension $5$.
We have $ \ell(r 1_2) = \exp((\log r) H_2) = {\rm diag}(r,1,r^{-1},1,r,1,r^{-1}) $ for $ r>0 $, and $M$ centralizes $ H_2 $.
Every $ p \in P $ is uniquely written as $ p = \ell(g) u $ with $ g \in {\rm GL}_2(\R) $ and $ u \in U $, and we put $ m(p) = g $.
The modulus character of $ P $ is $ \delta_{P}(p) = |\det m(p)|^3 $.
For example, $ a(t_1,t_2) = \ell({\rm diag}(t_1^2t_2,t_1t_2)) $ and $ \det m(a(t_1,t_2)) = t_1^3 t_2^2 $.

For $ \ve \in \{0,1\} $ and $ s \in \C $, let $ I_{\ve}(s) $ be the space of smooth functions $ f $ on $ G $ satisfying
\[
  f( \ell(g) u x) = \sgn( \det g)^{\ve}\, |\det g|^{s+1} f(x) \qquad (g \in {\rm GL}_2(\R), \ u \in U, \ x \in G),
\]
that is, $ f(px) = \sgn( \det m(p))^{\ve}\, |\det m(p)|^{s+1} f(x) $ for $ p \in P $, on which $G$ acts by the right translation.
Thus $ I_0(s) = {\rm Ind}_{P}^G (\delta_{P}^{(s+1)/3}) $.
By the Iwasawa decomposition $ G=PK $, an element $ f$ of $ I_{\ve}(s) $ is determined by its restriction to $K$,
and a smooth function $ f_0 $ on $K$ extends to an element of $ I_{\ve}(s) $ if and only if $ f_0(pk) = \sgn( \det m(p))^{\ve} f_0(k) $ for $ p \in P \cap K = M \cap K $.
The group $ M \cap K = \ell({\rm O}(2)) $ is generated by $ \ell({\rm SO}(2)) = \exp ( \R \, M(0,e_2,e_2) ) $ and the elements
\[
  a(\ve_1,\ve_2) = \iota( {\rm diag}(\ve_1 \ve_2, \ve_1, \ve_2) ) = \ell( {\rm diag}(\ve_2,\ve_1\ve_2) ) \qquad (\ve_1,\ve_2 \in \{ \pm 1 \}),
\]
for which $ \det m(a(\ve_1,\ve_2)) = \ve_1 $.

All the sections in this paper are of the following form.
Let $ (\tau,V) $ be one of the $K$-modules in \S \ref{subsec:rep_K}, and $ \vartheta $ a linear form on $V$ such that
$ \vartheta(\tau(p)v) = \sgn(\det m(p))^{\ve} \vartheta(v) $ for $ p \in M \cap K $ and $ v \in V $.
Then, for each $ v \in V $, we have an element $ f $ of $ I_{\ve}(s) $ in the $K$-type $ (\tau,V) $ defined by
\[
   f(pk) = \sgn( \det m(p))^{\ve}\, |\det m(p)|^{s+1} \vartheta( \tau(k) v) \qquad (p \in P, \ k \in K).
\]
We use the following four types of linear forms, and the vectors in the images of the $K_0$-homomorphisms $ j $, $ j_\kappa $ and $ j'_\kappa $ in \S \ref{subsec:rep_K}.

\medskip

\noindent
(1) Let $ f_s^{\circ} $ be the element of $ I_0(s) $ such that $ f_s^{\circ}(k) = 1 $ for all $ k\in K $.
This is the case of the trivial representation $ V_{(0,0)} = \C $.

\medskip

\noindent
(2) We define $ \eta : V_{(2,1)} \to \C $ by
\[
   \eta( M( (a_{ij}), b,-b) ) = a_{11}-a_{33}.
\]
Since $ \eta(X) = \frac12 {\rm tr}(X H_2) $ and $ M $ centralizes $H_2$, we have $ \eta \in {\rm Hom}_{M \cap K}(V_{(2,1)} ,\C) $.
For $ u \in U_1 $ we define $ f_{s,u} \in I_0(s) $ by
\[
   f_{s,u} ( pk) = |\det m(p)|^{s+1} \eta \bigl( \tau_{(2,1)}(k) j(u) \bigr) \qquad (p \in P, \ k \in K).
\]

\medskip

\noindent
(3) For $ \kappa \ge 0 $, we define $ \eta_\kappa : V_{(\kappa,\kappa)} \to \C $ by
\[
  \eta_\kappa(j_\kappa(u)) = B_\kappa(u, u_{(0,\kappa,0)} ) \qquad (u \in U_\kappa).
\]
The subgroup $ \exp ( \R \, M(0,e_2,e_2) ) $ fixes $ \xi_2 $, and $ a(\ve_1,\ve_2) $ $(\ve_1,\ve_2 \in \{ \pm 1\})$ acts on $ \xi_2 $ by
$ \ve_1 = \det m(a(\ve_1,\ve_2)) $. Therefore $ \tau_{(\kappa,\kappa)}(p) $ multiplies $ j_\kappa(u_{(0,\kappa,0)}) $ by $ \sgn( \det m(p))^\kappa $ for $ p \in M \cap K $, and hence
\[
  \eta_\kappa(\tau_{(\kappa,\kappa)}(p) v ) = \sgn( \det m(p))^\kappa \eta_\kappa(v) \qquad (p \in M \cap K, \ v \in V_{(\kappa,\kappa)}).
\]
Hence, for $ u \in U_\kappa $ and
\[
  \ve \in \{0,1\}, \qquad \ve \equiv \kappa \pmod 2,
\]
we can define $ f^{(\kappa)}_{s,u} \in I_{\ve}(s) $ by
\[
   f^{(\kappa)}_{s,u} ( pk) = \sgn( \det m(p))^{\kappa}\, |\det m(p)|^{s+1} \eta_\kappa \bigl( \tau_{(\kappa,\kappa)}(k) j_\kappa(u) \bigr) \qquad (p \in P, \ k \in K).
\]
Since the linear forms on $ U_\kappa $ invariant under the rotations around the $ z_2 $-axis are the multiples of $ \eta_\kappa \circ j_\kappa $,
Frobenius reciprocity shows that $ V_{(\kappa,\kappa)} $ occurs in $ I_{\ve}(s)|_K $ only if $ \ve \equiv \kappa \pmod 2 $.
In particular, when $\kappa$ is odd, $ V_{(\kappa,\kappa)} $ does not occur in $ I_0(s) $, and $ f^{(\kappa)}_{s,u} $ is a section of the twisted space $ I_1(s) $.

\medskip

\noindent
(4) We define a linear form $ \eta' $ on $ V_{(2,1)} $ by
\[
   \eta'( M( (a_{ij}), b,-b) ) = a_{13}.
\]
The elements $ M(E_{13},0,0) $ and $ M(E_{31},0,0) $ span $ \g_{3\alpha_1+2\alpha_2} $ and $ \g_{-(3\alpha_1+2\alpha_2)} $, respectively, and
the definition of $ \ell $ implies, for $ g \in {\rm GL}_2(\R) $,
\[
   \Ad(\ell(g)) M(E_{13},0,0) = \det g \cdot M(E_{13},0,0), \qquad \Ad(\ell(g)) M(E_{31},0,0) = (\det g)^{-1} M(E_{31},0,0).
\]
Since $ \eta'(X) = \frac14 {\rm tr}( X \, M(E_{13}+E_{31},0,0) ) $, we get
\[
   \eta'( \tau_{(2,1)}(p) X ) = \sgn(\det m(p)) \, \eta'(X) \qquad (p \in M \cap K, \ X \in V_{(2,1)}).
\]
Thus $ M \cap K $ acts on the linear forms $ \eta $ and $ \eta' $ on $ V_{(2,1)} $ by the trivial character and by $ \sgn \circ \det \circ \, m $, respectively.
For $ \kappa \ge 2 $, we define $ \eta'_\kappa : V_{(\kappa,\kappa-1)} \to \C $ as the restriction of the linear form $ \eta' \otimes \eta_{\kappa-2} $ on $ V_{(2,1)} \otimes V_{(\kappa-2,\kappa-2)} $. Then
\[
   \eta'_\kappa( \tau_{(\kappa,\kappa-1)}(p) v ) = \sgn(\det m(p))^{\kappa-1} \, \eta'_\kappa(v) \qquad (p \in M \cap K, \ v \in V_{(\kappa,\kappa-1)}).
\]
Hence, for $ u \in U_\kappa $ and
\[
  \ve \in \{0,1\}, \qquad \ve \equiv \kappa-1 \pmod 2,
\]
we can define $ f^{(\kappa,\kappa-1)}_{s,u} \in I_{\ve}(s) $ by
\[
   f^{(\kappa,\kappa-1)}_{s,u} ( pk) = \sgn( \det m(p))^{\kappa-1}\, |\det m(p)|^{s+1} \eta'_\kappa \bigl( \tau_{(\kappa,\kappa-1)}(k) j'_\kappa(u) \bigr) \qquad (p \in P, \ k \in K).
\]
When $ \kappa = 2 $, we have $ \eta'_2 = \eta' $, and
the sections $ f^{(2,1)}_{s,u} \in I_1(s) $ $ (u \in U_2) $ are the counterparts of the sections $ f_{s,u} \in I_0(s) $ $ (u \in U_1) $ in (2), with $ \eta $ and $ j $ replaced by $ \eta' $ and $ j'_2 $.

\medskip

For the computation of the zeta integrals, we write the sections in (3) and (4) in terms of polynomials.
For $ k \in K $ we define a linear form $ \la_{k} $ and a quadratic form $ \varpi_{k} $ in $ z = (z_1,z_2,z_3) $ by
\[
  \la_{k}(z) = \sum_{i=1}^3 \vr(k)_{2,i} \, z_i, \qquad
  \varpi_{k}(z) = \eta' \bigl( \tau_{(2,1)}(k) M( S_z,0,0) \bigr),
\]
where $ 1_3 $ is the unit matrix and $ S_z = {}^t z z - \tfrac13 (z_1^2+z_2^2+z_3^2) 1_3 \in {\mathcal S} $ is the symmetric matrix of trace $0$ with the off-diagonal entries $ z_iz_j $.
For example, $ \la_1 = z_2 $ and $ \varpi_1 = z_1z_3 $.
The image of $ \la_{k}^\kappa $ in $ U_\kappa $ is $ \tau_\kappa(\vr(k)^{-1}) u_{(0,\kappa,0)} $, and hence
$ \eta_\kappa( \tau_{(\kappa,\kappa)}(k) j_\kappa(u) ) = B_\kappa( u, \la_{k}^\kappa ) $ for $ u \in U_\kappa $.
Then (\ref{eqn:j_kappa}) and the normalization of $ B_\kappa $ and $ B_{\kappa-2} $ imply, for $ a \in \C^3 $ with $ {}^t a a = 0 $,
\begin{align} \label{eqn:product}
\begin{split}
  f^{(\kappa,\kappa-1)}_{s,u_{a,\kappa}}(k)
   & = \eta' \bigl( \tau_{(2,1)}(k) M(a \, {}^t a,0,0) \bigr) \cdot \eta_{\kappa-2} \bigl( \tau_{(\kappa-2,\kappa-2)}(k) j_{\kappa-2} ( u_{a,\kappa-2} ) \bigr) \\
   & = \varpi_{k}({}^t a) \, \la_{k}({}^t a)^{\kappa-2} = B_\kappa \bigl( u_{a,\kappa}, \varpi_{k} \la_{k}^{\kappa-2} \bigr) \qquad (k \in K),
\end{split}
\end{align}
where $ \varpi_{k} \la_{k}^{\kappa-2} $ stands for its image in $ U_\kappa $.
Since the elements $ u_{a,\kappa} $ with $ {}^t a a = 0 $ span $ U_\kappa $, we obtain, for all $ u \in U_\kappa $,
\begin{align} \label{eqn:poly}
   f^{(\kappa)}_{s,u} (k) = B_\kappa( u, \la_{k}^\kappa ), \qquad
   f^{(\kappa,\kappa-1)}_{s,u} (k) = B_\kappa( u, \varpi_{k} \la_{k}^{\kappa-2} ) \qquad (k \in K).
\end{align}
Moreover, since $ j $, $ j_\kappa $ and $ j'_\kappa $ are $K_0$-homomorphisms, we have, for $ g \in G $ and $ h \in {\rm SO}(3) $,
\begin{align} \label{eqn:K0_equiv}
   f_{s,u}(g \, \iota(h)) = f_{s,hu}(g), \qquad
   f^{(\kappa)}_{s,u}(g \, \iota(h)) = f^{(\kappa)}_{s,\tau_\kappa(h)u}(g), \qquad f^{(\kappa,\kappa-1)}_{s,u}(g \, \iota(h)) = f^{(\kappa,\kappa-1)}_{s,\tau_\kappa(h)u}(g).
\end{align}
By (\ref{eqn:product}), the restriction of $ f^{(\kappa,\kappa-1)}_{s,u} $ to $K$ is a sum of products of two functions on $K$:
one is a matrix coefficient of $ V_{(2,1)} $ with respect to $ \eta' $, and the other is the restriction of $ f^{(\kappa-2)}_{s,u''} $ $ (u'' \in U_{\kappa-2}) $.

%%%%%%%%%%%%%%%%%%%%%%%%%%%
\subsection{Whittaker functions on $ {\rm GL}_3(\R) $} \label{subsec:Whittaker}

In this subsection we recall the explicit formulas of Whittaker functions on $ {\rm GL}_3(\R) $. See \cite{HIM} for details.

Let $ N $ be the group of upper triangular unipotent matrices in $ {\rm GL}_3(\R) $ and $ \psi_N $ the character of $N$
defined by $ \psi_N(n) = \psi(n_{12}+n_{23}) $ for $ n=(n_{ij}) \in N $.
For an irreducible generic representation $ \pi $ of $ {\rm GL}_3(\R) $, we denote by $ {\mathcal W}(\pi,\psi) $ the Whittaker model of $ \pi $ with respect to $ \psi_N $;
it consists of functions $W$ on $ {\rm GL}_3(\R) $ satisfying $ W(ng) = \psi_N(n) W(g) $ $(n \in N)$.

For $ \nu \in \C $ and $ \delta \in \{0,1\} $ let $ \chi_{(\nu,\delta)} $ be the character $ t \mapsto \sgn(t)^{\delta} |t|^{\nu} $ of $ \R^{\times} $.
For $ (\nu_1,\nu_2,\nu_3) \in \C^3 $ and $ (\delta_1,\delta_2,\delta_3) \in \{0,1\}^3 $ we denote by
$ \pi_{(\nu_1,\nu_2,\nu_3),(\delta_1,\delta_2,\delta_3)} $ the principal series representation of $ {\rm GL}_3(\R) $ induced from the character
$ \chi_{(\nu_1,\delta_1)} \boxtimes \chi_{(\nu_2,\delta_2)} \boxtimes \chi_{(\nu_3,\delta_3)} $ of the upper triangular Borel subgroup (normalized induction).
For $ \nu_1,\nu_2 \in \C $, $ \kappa \in \Z_{\ge 2} $ and $ \delta \in \{0,1\} $, we denote by $ \pi_{(\nu_1,\kappa),(\nu_2,\delta)} $ the generalized principal series representation of
$ {\rm GL}_3(\R) $ induced from the representation $ D_{(\nu_1,\kappa)} \boxtimes \chi_{(\nu_2,\delta)} $ of the standard parabolic subgroup with the Levi part
$ {\rm GL}_2(\R) \times {\rm GL}_1(\R) $, where $ D_{(\nu_1,\kappa)} $ is the essentially discrete series representation of $ {\rm GL}_2(\R) $
with $ L(s,D_{(\nu_1,\kappa)}) = \GC(s+\nu_1+\frac{\kappa-1}{2}) $.
Throughout this paper we assume that these induced representations are irreducible.
The archimedean $L$-factors for the adjoint representation are
\begin{align} \label{eqn:L_ps}
 L(s,\pi_{(\nu_1,\nu_2,\nu_3),(\delta_1,\delta_2,\delta_3)}, \Ad) & = \GR(s)^2 \prod_{ 1 \le i \neq j \le 3 } \GR(s+\nu_i-\nu_j+|\delta_i-\delta_j|),
\\
 \label{eqn:L_gps}
\begin{split}
 L(s,\pi_{(\nu_1,\kappa),(\nu_2,\delta)},\Ad) & = \GR(s) \GR(s+1) \GC(s+\kappa-1) \\
  & \times \GC(s+\nu_1-\nu_2+\tfrac{\kappa-1}{2}) \GC(s-\nu_1+\nu_2+\tfrac{\kappa-1}{2})
\end{split}
\end{align}
(see \cite{Kn} for the local Langlands correspondence).
Since the zeta integral depends only on the restriction of $W$ to $ {\rm SL}_3(\R) $ and the twist of $\pi$ by $ |\det|^{c} $ shifts all $ \nu_i $ by $c$,
we assume
\[
  \nu_1+\nu_2+\nu_3 = 0 \ \ \text{for $ \pi_{(\nu_1,\nu_2,\nu_3),(\delta_1,\delta_2,\delta_3)} $}, \qquad  2\nu_1+\nu_2 = 0 \ \ \text{for $ \pi_{(\nu_1,\kappa),(\nu_2,\delta)} $}
\]
throughout this paper. Similarly, twisting by $ \sgn \circ \det $, we may assume that $ (\delta_1,\delta_2,\delta_3) = (0,0,0) $ or
exactly one of $ \delta_i $ is $1$ for $ \pi_{(\nu_1,\nu_2,\nu_3),(\delta_1,\delta_2,\delta_3)} $.

We recall the explicit formulas of Whittaker functions at the minimal $K_0$-types.
A $K_0$-homomorphism $ \varphi : U_\kappa \to {\mathcal W}(\pi,\psi) $ means a linear map satisfying
$ \varphi(\tau_\kappa(h)u)(g) = \varphi(u)(gh) $ for $ h \in {\rm SO}(3) $ and $ g \in {\rm GL}_3(\R) $
(see \S \ref{subsec:rep_K} for the definition of $ (\tau_\kappa,U_\kappa) $).
Because of the Iwasawa decomposition, the map $ u \mapsto \varphi(u)|_{{\rm SL}_3(\R)} $ is determined by the values of $ \varphi(u) $ at $ {\rm diag}(t_1t_2, t_1, t_1^{-2} t_2^{-1}) $ $ (t_1,t_2>0) $ as $u$ ranges over a basis of $ U_\kappa $.

\begin{prop} \label{prop:Whittaker} {\rm (\cite{Bu}, \cite{MIO}, \cite{Mi}, \cite{HIM})}
In the following, the paths of integration are the vertical lines with sufficiently large real parts.

\noindent
{\rm (i)} Let $ \pi = \pi_{(\nu_1,\nu_2,\nu_3),(0,0,0)} $ with $ \nu_1+\nu_2+\nu_3 = 0 $. There is a $K_0$-homomorphism $ \varphi:  U_0 \to \mathcal{W}(\pi,\psi) $ such that
\begin{align*}
 \varphi(1) ({\rm diag}(t_1 t_2, t_1, t_1^{-2} t_2^{-1}) )
& = \frac{ t_1^3 t_2^2}{ (4\pi \sqrt{-1})^2} \int_{s_1,s_2}  V_{\nu}(s_1,s_2) \, t_2^{-s_1} (t_1^3 t_2)^{-s_2} \,ds_1ds_2,
\end{align*}
where $ \nu = (\nu_1,\nu_2,\nu_3) $ and
\[
  V_{\nu}(s_1,s_2) = \frac{ \GR(s_1+\nu_1) \GR(s_1+\nu_2) \GR(s_1+\nu_3)  \GR(s_2-\nu_1) \GR(s_2-\nu_2) \GR(s_2-\nu_3)}{ \GR(s_1+s_2)}.
\]
{\rm (ii)} Let $ \pi = \pi_{(\nu_1,\nu_2,\nu_3),(1,0,0)} $ with $ \nu_1+\nu_2+\nu_3 = 0 $. There is a $K_0$-homomorphism $ \varphi:  U_1 \to \mathcal{W}(\pi,\psi) $ such that
\begin{align*}
 \varphi(e_i) ({\rm diag}(t_1 t_2, t_1, t_1^{-2} t_2^{-1}) )
& = \frac{ t_1^3 t_2^2}{ (4\pi \sqrt{-1})^2} \int_{s_1,s_2}  V_{i}(s_1,s_2) \, t_2^{-s_1} (t_1^3 t_2)^{-s_2} \,ds_1ds_2 \qquad (i=1,2,3),
\end{align*}
where
\begin{align*}
 V_1 (s_1,s_2) & = \sqrt{-1} \, \GR(s_1+\nu_1) \GR(s_1+\nu_2+1) \GR(s_1+\nu_3+1) \\
   & \times  \frac{ \GR(s_2-\nu_1+1)\GR(s_2-\nu_2)\GR(s_2-\nu_3)}{\GR(s_1+s_2+1)},
\\
 V_2(s_1,s_2) & =   \GR(s_1+\nu_1+1) \GR(s_1+\nu_2) \GR(s_1+\nu_3) \\
   & \times \frac{ \GR(s_2-\nu_1+1)\GR(s_2-\nu_2)\GR(s_2-\nu_3)}{\GR(s_1+s_2)},
\\
  V_3(s_1,s_2) & = (\sqrt{-1})^{-1} \GR(s_1+\nu_1+1) \GR(s_1+\nu_2) \GR(s_1+\nu_3) \\
   & \times \frac{ \GR(s_2-\nu_1)\GR(s_2-\nu_2+1)\GR(s_2-\nu_3+1)}{\GR(s_1+s_2+1)}.
\end{align*}
{\rm (iii)} Let $ \pi = \pi_{(\nu_1,\kappa),(\nu_2,\delta)} $ with $ 2\nu_1+\nu_2 = 0 $. There is a $K_0$-homomorphism $ \varphi:  U_\kappa \to \mathcal{W}(\pi,\psi) $ such that, for $ l=(l_1,l_2,l_3) $ with $ l_1+l_2+l_3 = \kappa $,
\begin{align*}
 \varphi(u_{l}) ({\rm diag}(t_1 t_2, t_1, t_1^{-2} t_2^{-1}) )
& = (\sqrt{-1})^{l_1-l_3} \frac{ t_1^3 t_2^2}{ (4\pi \sqrt{-1})^2} \int_{s_1,s_2}  V_{l}(s_1,s_2) \, t_2^{-s_1} (t_1^3 t_2)^{-s_2} \,ds_1ds_2,
\end{align*}
where
\[
 V_{l}(s_1,s_2) = \GC(s_1+\nu_1+\tfrac{\kappa-1}{2})  \GC(s_2-\nu_1+\tfrac{\kappa-1}{2})
  \frac{\GR(s_1+\nu_2+l_1) \GR(s_2-\nu_2+l_3)}{ \GR(s_1+s_2+l_1+l_3) }.
\]
\end{prop}

The formula (i) is due to Bump \cite{Bu}. The formulas (ii) and (iii) are given in \cite[\S 4.4]{HIM} and \cite[\S 4.6]{HIM}, respectively,
based on \cite{MIO} and \cite{Mi}; there the representations $U_\kappa$ are regarded as representations of $ {\rm O}(3) $, and
the radial coordinates $ {\rm diag}(y_1y_2y_3,y_2y_3,y_3) $ are used, which are related to ours by $ y_1 = t_2 $, $ y_2 = t_1^3t_2 $ on $ {\rm SL}_3(\R) $.
In the notation of \S \ref{subsec:RS} we have
\begin{align} \label{eqn:V_and_Vmu}
  V_{\nu} = V_{\nu,0}, \qquad V_1 = \sqrt{-1} \, V_{(\nu_1,\nu_2+1,\nu_3+1),1}, \qquad V_3 = (\sqrt{-1})^{-1} V_{(\nu_1+1,\nu_2,\nu_3),1},
\end{align}
while $ V_2 $ is not of the form $ V_{\mu,\la} $.

%%%%%%%%%%%%%%%%%%%%%%%%%%%
\subsection{The zeta integrals} \label{subsec:zeta}

Let
\[
N_2  = \Bigl\{ \begin{pmatrix}1&-x&z \\ 0&1&x \\  0&0&1 \end{pmatrix} \Bigm| x,z \in \R \Bigr\}, \qquad \gamma_0 = \chi_{-(\alpha_1+\alpha_2)}(1) \, w_{\alpha_2} \in G.
\]
The character $ \psi_N $ is trivial on $ N_2 $. Moreover, we can check that
\[
  \gamma_0 \, \iota(n) \gamma_0^{-1} \in P, \qquad  \det m( \gamma_0 \, \iota(n) \gamma_0^{-1}) = 1  \qquad (n \in N_2).
\]
Hence, for $ W \in {\mathcal W}(\pi,\psi) $ and $ f_s \in I_{\ve}(s) $, the function $ g \mapsto W(g) f_s(\gamma_0 \, \iota(g)) $ on $ {\rm SL}_3(\R) $ is left $N_2$-invariant.
The local zeta integral is defined by
\begin{align*}
 Z(s,W, f_s )
& = \int_{N_2 \backslash {\rm SL}_3(\R)} W(g)  f_s ( \gamma_0 \, \iota(g)) \,d\dot{g}.
\end{align*}
It converges absolutely for sufficiently large $ {\rm Re}(s) $ (cf. \cite{Ti}).
Every $ g \in N_2 \backslash {\rm SL}_3(\R) $ can be written as
\[
 g = \chi_{\alpha_2}(z) \, a(t_1,t_2) k, \qquad z \in \R, \ \, t_1,t_2>0, \ \, k \in K_0,
\]
and we normalize the invariant measure by
\[
   d\dot{g} =\frac{1}{ t_1^6 t_2^4} \, dz \, \frac{dt_1}{t_1} \, \frac{dt_2}{t_2} \, dk, \qquad \int_{K_0} dk = 1.
\]
Here and below we write $ \chi_{\alpha_2}(z) $, $ a(t_1,t_2) $ also for the corresponding elements of $ {\rm SL}_3(\R) $. Note that
$ W(\chi_{\alpha_2}(z) g) = \psi(z) W(g) $.

To compute $ f_s(\gamma_0 \, g) $ we need the following decompositions.

\begin{lem} \label{lem:PK}
{\rm (i)} For $ z \in \R $ and $ t_1,t_2>0 $, we have
\begin{align*}
 \gamma_0 \, \chi_{\alpha_2}(z) a(t_1,t_2)
& = a(t_1t_2, t_2^{-1}) \, \chi_{-\alpha_2}(-\tfrac{z}{t_2}) \, \chi_{-(\alpha_1+\alpha_2)}(t_1) \, w_{\alpha_2}.
\end{align*}
{\rm (ii)} For $ x,y \in \R $, set $ c = \sqrt{1+y^2} $ and $ d = \sqrt{x^2 + (1+y^2)^3} $.
Then we have
\[
 \chi_{-\alpha_2}(x) \chi_{-(\alpha_1+\alpha_2)}(y) = p_0(x,y) k_0(x,y),
\]
where
{\small \renewcommand{\arraystretch}{1.45}
\begin{align*}
 p_0(x,y)
& = \begin{pmatrix}
 \frac{c}{d} & \frac{x}{c^2 d} & 0 & \frac{\sqrt{2}y}{c^2} & 0 & -\frac{x y^2}{c^2 d} & -\frac{c y^2}{d} \\
 0 & \frac{d}{c^2} & 0 & \frac{\sqrt{2} xy}{c^2} & 0 & -\frac{x^2 y^2}{c^2 d} & -\frac{c x y^2}{d} \\
 0 & 0 & c & 0 & 0 & 0 & 0 \\
 0 & 0 & 0 & 1 & 0 & -\frac{\sqrt{2}xy}{d} & -\frac{\sqrt{2}c^3 y}{d} \\
 \frac{xy}{cd} &  -\frac{c^2y}{d} & 0 & 0 & \frac{1}{c} & 0 & 0 \\
 0 & 0 & \frac{y}{c} & 0 & 0 & \frac{c^2}{d} & -\frac{x}{c d} \\
 0 & 0 & -\frac{x y}{c} & 0 & 0 & 0 & \frac{d}{c} \end{pmatrix} \in P,
\\
 k_0(x,y)
& = \begin{pmatrix}
  \frac{c}{d} & -\frac{x}{cd} & 0 & -\frac{\sqrt{2}cy}{d} & \frac{xy}{cd} & 0 & -\frac{cy^2}{d} \\
  \frac{x}{c^2d} & \frac{c^2}{d} & 0 & -\frac{\sqrt{2}xy}{c^2d} & -\frac{c^2y}{d} & 0 & -\frac{xy^2}{c^2d} \\
  0 & 0 & \frac{1}{c} & 0  & 0 & \frac{y}{c} & 0 \\
  \frac{\sqrt{2}y}{c^2} & 0 & 0 & \frac{1-y^2}{c^2} & 0 & 0 & \frac{\sqrt{2}y}{c^2} \\
  0 & \frac{y}{c} & 0 & 0 & \frac{1}{c} & 0 & 0 \\
 -\frac{xy^2}{c^2d} & 0 & -\frac{c^2 y}{d} & -\frac{\sqrt{2}xy}{c^2d} & 0 & \frac{c^2}{d} & \frac{x}{c^2 d} \\
 -\frac{cy^2}{d} & 0 & \frac{xy}{cd} & -\frac{\sqrt{2}c y}{d} & 0 & -\frac{x}{cd} & \frac{c}{d}
 \end{pmatrix} \in K.
\end{align*}}
Moreover $ \det m(p_0(x,y)) = d^{-1} $.

\noindent
{\rm (iii)} For $ g = k_0(x,y) w_{\alpha_2} \in K $, we have
\[
 \eta \bigl( \tau_{(2,1)} ( g ) j(e_i) \bigr)
  = \begin{cases}
   6 \, d^{-2} xy  & \text{if $i=1$},  \\  6 \, d^{-2} c^4 y & \text{if $i=2$},  \\ -6 \, d^{-2} x y^2 & \text{if $i=3$},
  \end{cases}
\]
and the forms $ \la_g $ and $ \varpi_g $ defined in \S \ref{subsec:sections} are given by
\[
  \la_g(z) = d^{-1} \{ -(1+y^2)z_1+xz_2+y(1+y^2)z_3 \}, \qquad \varpi_g(z) = d^{-1} ( x z_1z_3 - y^3 z_1z_2 + z_2z_3 ).
\]
\end{lem}

\bpf
These are verified by direct computation of matrices.
For (i), note that $ w_{\alpha_2} \chi_{\alpha_2}(z) w_{\alpha_2}^{-1} = \chi_{-\alpha_2}(-z) $ and
$ w_{\alpha_2} a(t_1,t_2) w_{\alpha_2}^{-1} = a(t_1t_2,t_2^{-1}) $.
For (ii), the product $ p_0(x,y) k_0(x,y) $ is the matrix (\ref{eqn:unipotent}),
the matrix $ k_0(x,y) $ is orthogonal, and
\[
  m(p_0(x,y)) = \begin{pmatrix} 1/c & -xy/(cd) \\ 0 & c/d \end{pmatrix}.
\]
For (iii) we use $ \eta(X) = \frac12 {\rm tr}(X H_2) $, $ \eta'(X) = \frac14 {\rm tr}( X \, M(E_{13}+E_{31},0,0) ) $ and
the fact that $ \vr(g)_{2i} $ is the coefficient of $ \xi_i $ in
$ g^{-1} \xi_2 = {}^t g \, \xi_2 = d^{-1} \{ -(1+y^2) \xi_1 + x \xi_2 + y(1+y^2) \xi_3 \} $.
\epf

\smallskip

By Lemma \ref{lem:PK} (i), (ii) and $ \det m(a(t_1t_2,t_2^{-1})) = t_1^3 t_2 $, we have, for $ f_s \in I_{\ve}(s) $ and $ k \in K_0 $,
\begin{align} \label{eqn:f_gamma}
 f_s( \gamma_0 \, \chi_{\alpha_2}(z) a(t_1,t_2) k ) = \frac{ (t_1^3 t_2)^{s+1} }{ \{ (z/t_2)^2 +(1+t_1^2)^3 \}^{(s+1)/2} } \, f_s( k_0(-\tfrac{z}{t_2},t_1) w_{\alpha_2} k).
\end{align}

%%%%%%%%%%%%%%%%%%%%%%%%%%%
\subsection{Reduction to Barnes integrals} \label{subsec:reduction}

We recall the following formulas (cf. \cite{GR}).

\begin{lem} \label{Bessel}
{\rm (i)} For $ {\rm Re}(2\rho) > {\rm Re}(\sigma)>0 $,
$$ \int_{\R_+}  (x^2+1)^{-\rho} x^{\sigma} \,\frac{dx}{x} = \frac{\GR(\sigma)\GR(2\rho-\sigma)}{2 \,\GR(2\rho)}. $$
{\rm (ii)} Let $ c>0 $ and $ l \in \Z_{\ge 0} $. For $ {\rm Re}(\sigma)>0 $ and $ {\rm Re}(2\rho) > l+1 $,
\begin{align*}
 & \int_{\R_+} \int_{\R} \exp(2\pi \sqrt{-1} xy) (x^2 + c^2)^{-\rho} x^{l} y^{\sigma} \,dx \dfrac{dy}{y}
\\
& = (\sqrt{-1})^{l} c^{-\sigma-2\rho +l+1} \frac{\GC(\sigma) }{ \GR(\sigma+1-l) } \cdot \frac{ \GR(\sigma+2\rho-l-1)}{2 \,\GR(2\rho)} .
\end{align*}
\end{lem}

\bpf
(i) is well-known, and so is (ii) for $ l=0 $, where $ \GC(\sigma)/\GR(\sigma+1) = \GR(\sigma) $.
Let $ l \ge 1 $. Since $ x^l \exp(2\pi \sqrt{-1} xy) = (2\pi \sqrt{-1})^{-l} \pa_y^l \exp(2\pi \sqrt{-1} xy) $,
integration by parts in $y$ shows, for $ {\rm Re}(\sigma)>l $, that the left hand side of (ii) is
\begin{align*}
 & \frac{ (1-\sigma)_l }{ (2\pi \sqrt{-1})^l } \int_{\R_+} \int_{\R} \exp(2\pi \sqrt{-1} xy) (x^2 + c^2)^{-\rho} y^{\sigma-l} \,dx \dfrac{dy}{y}
\\
 & = \frac{ (1-\sigma)_l }{ (2\pi \sqrt{-1})^l } \, c^{-\sigma-2\rho +l+1} \frac{\GR(\sigma-l)  \GR(\sigma+2\rho-l-1)}{2 \,\GR(2\rho)}.
\end{align*}
By (\ref{eqn:Gamma_shift}) and the duplication formula, $ (1-\sigma)_l \, \GR(\sigma-l) = (-2\pi)^{l} \GC(\sigma)/\GR(\sigma+1-l) $, which gives (ii) for $ {\rm Re}(\sigma)>l $.
Since the inner integral is a bounded and rapidly decreasing function of $y$, both sides are holomorphic for $ {\rm Re}(\sigma)>0 $ and (ii) holds there.
\epf

\begin{lem} \label{lem:Mellin}
Let $ q, l,m,n $ be non-negative integers and $V$ one of the functions in Proposition \ref{prop:Whittaker}, and put
\[
 W_V(a(t_1,t_2)) = \frac{ t_1^3 t_2^2}{ (4\pi \sqrt{-1})^2} \int_{s_1,s_2}  V(s_1,s_2) \, t_2^{-s_1} (t_1^3 t_2)^{-s_2} \,ds_1ds_2 \qquad (t_1,t_2>0).
\]
Then, for sufficiently large $ {\rm Re}(s) $, the integral
\begin{align*}
 \int_{\R} \int_{(\R_+)^2} \psi(z) \, W_V(a(t_1,t_2)) \, \frac{ (t_1^3 t_2)^{s+1} }{ \{ (z/t_2)^2 +(1+t_1^2)^3 \}^{(s+q+1)/2} }
  \Bigl( \frac{z}{t_2} \Bigr)^l (1+t_1^2)^{m} t_1^n \, \frac{1}{t_1^6t_2^4} \,dz \frac{dt_1}{t_1} \frac{dt_2}{t_2}
\end{align*}
is equal to
\begin{align*}
& \frac{ (\sqrt{-1})^l }{ 4 \, \GR(s+q+1) } \cdot \bi{2} \int_{s_1,s_2} V(s_1,s_2) \, \frac{ \GC(s-s_1-s_2) }{ \GR(s-s_1-s_2+1-l) }
\\
& \times \frac{ \GR(2s-s_1-s_2+q-l) \GR(3s-3s_1+3q-3l-2m-n) \GR(3s-3s_2+n) }{ \GR(6s-3s_1-3s_2+3q-3l-2m) } \,ds_1ds_2.
\end{align*}
\end{lem}

\bpf
We insert the definition of $ W_V $ and change the order of integration, which is justified for large $ {\rm Re}(s) $ by Stirling's formula.
After the substitution $ z \to z t_2 $, the integral over $ (z,t_1,t_2) $ becomes
\begin{align*}
 \int_{\R_+} \Bigl\{ \int_{\R_+} \int_{\R} \exp(2\pi \sqrt{-1} t_2 z)  \{ z^2 + (1+t_1^2)^3\}^{-\frac{s+q+1}{2}} z^l \, t_2^{s-s_1-s_2} \,dz \frac{dt_2}{t_2} \Bigr\}
   (1+t_1^2)^m \, t_1^{3s-3s_2+n} \, \frac{dt_1}{t_1}.
\end{align*}
By Lemma \ref{Bessel} (ii) with $ c = (1+t_1^2)^{3/2} $, the inner integral is
\[
   (\sqrt{-1})^{l} (1+t_1^2)^{-\frac32(2s-s_1-s_2+q-l)} \frac{\GC(s-s_1-s_2) }{ \GR(s-s_1-s_2+1-l) } \cdot \frac{ \GR(2s-s_1-s_2+q-l)}{2 \,\GR(s+q+1)},
\]
and then the integral over $ t_1 $ is computed by Lemma \ref{Bessel} (i).
\epf

\smallskip

Now we can express the zeta integrals in terms of Barnes integrals.
Recall the integral $ J(V;c_1,c_2;c_3,c_4) $ defined in \S \ref{subsec:transfer}.

\begin{prop} \label{prop:zeta_Barnes}
Let $ {\rm Re}(s) $ be sufficiently large, and let $ \pi $ and $ \varphi $ be as in Proposition \ref{prop:Whittaker};
in particular, $ \nu_1+\nu_2+\nu_3 = 0 $ in {\rm (i)}, {\rm (ii)} and $ 2\nu_1+\nu_2 = 0 $ in {\rm (iii)}, {\rm (iv)}.

\noindent
{\rm (i)} In the spherical case,
\[
  Z(s,\varphi(1),f_s^{\circ}) = \frac{1}{4 \, \GR(s+1)} \, J(V_{\nu}; 0,0;0,0).
\]
{\rm (ii)} In the non-spherical case, for $ u,u' \in U_1 $,
\[
  Z(s,\varphi(u), f_{s,u'}) = \frac{ B_1(u,u') }{ 2 \, \GR(s+3)}
   \bigl\{ -\sqrt{-1} \, J(V_{1}; 1,1;2,1) + J(V_2; 0,2; 1,1) + \sqrt{-1} \, J(V_3; 1,1; 1,2) \bigr\}.
\]
{\rm (iii)} For $ \pi = \pi_{(\nu_1,\kappa),(\nu_2,\delta)} $ and $ u,u' \in U_\kappa $,
\[
  Z(s,\varphi(u), f^{(\kappa)}_{s,u'}) = \frac{ (-\sqrt{-1})^\kappa B_\kappa(u,u') }{ 4(2\kappa+1) \, \GR(s+\kappa+1)}
    \sum_{l_1+l_2+l_3 = \kappa}  \frac{\kappa!}{l_1! \, l_2! \, l_3!} J_{(l_1,l_2,l_3)}(s),
\]
where
\begin{align*}
 J_{(l_1,l_2,l_3)}(s)
& = \bi{2} \int_{s_1,s_2} V_{(l_1,l_2,l_3)}(s_1,s_2) \, \frac{ \GC(s-s_1-s_2) }{ \GR(s-s_1-s_2+1-l_2) }
\\
& \times \frac{ \GR(2s-s_1-s_2+l_1+l_3) \GR(3s-3s_1+l_1) \GR(3s-3s_2+l_3) }{ \GR(6s-3s_1-3s_2+l_1+l_3) } \,ds_1ds_2.
\end{align*}
{\rm (iv)} For $ \pi = \pi_{(\nu_1,\kappa),(\nu_2,\delta)} $ and $ u,u' \in U_\kappa $,
\[
  Z(s,\varphi(u), f^{(\kappa,\kappa-1)}_{s,u'}) = \frac{ (-\sqrt{-1})^{\kappa-1} B_\kappa(u,u') }{ 4(2\kappa+1) \, \GR(s+\kappa)}
    \sum_{l_1+l_2+l_3 = \kappa-2}  \frac{(\kappa-2)!}{l_1! \, l_2! \, l_3!} \bigl( J^{(1)}_{l}(s) + J^{(2)}_{l}(s) + J^{(3)}_{l}(s) \bigr),
\]
where, for $ l = (l_1,l_2,l_3) $, the integrals $ J^{(1)}_l(s) $, $ J^{(2)}_l(s) $ and $ J^{(3)}_l(s) $ are of the form
\begin{align*}
  \bi{2} \int_{s_1,s_2} & V(s_1,s_2) \, \frac{ \GC(s-s_1-s_2) }{ \GR(s-s_1-s_2+1-e) } \, \GR(2s-s_1-s_2+c_2) \\
   & \times \frac{ \GR(3s-3s_1+c_3) \GR(3s-3s_2+c_4) }{ \GR(6s-3s_1-3s_2+c_3+c_4) } \,ds_1ds_2
\end{align*}
with
\[
  (V; \, e; \, c_2; \, c_3,c_4) = \begin{cases}
   (V_{(l_1+1,l_2,l_3+1)}; \, l_2+1; \, l_1+l_3; \, l_1, \, l_3) & \text{for $ J^{(1)}_l(s) $}, \\
   (V_{(l_1+1,l_2+1,l_3)}; \, l_2; \, l_1+l_3+1; \, l_1, \, l_3+3) & \text{for $ J^{(2)}_l(s) $}, \\
   (V_{(l_1,l_2+1,l_3+1)}; \, l_2; \, l_1+l_3+1; \, l_1+3, \, l_3) & \text{for $ J^{(3)}_l(s) $}.
  \end{cases}
\]
\end{prop}

\bpf
(i) By (\ref{eqn:f_gamma}), $ f_s^{\circ}( \gamma_0 \, \chi_{\alpha_2}(z) a(t_1,t_2) k ) = (t_1^3 t_2)^{s+1} \{ (z/t_2)^2 +(1+t_1^2)^3 \}^{-(s+1)/2} $.
Since $ \varphi(1) $ is $K_0$-invariant, the assertion is Lemma \ref{lem:Mellin} with $ (q,l,m,n) = (0,0,0,0) $,
in view of $ \GC(s-s_1-s_2)/ \GR(s-s_1-s_2+1) = \GR(s-s_1-s_2) $ and (\ref{eqn:J_2fold}).

For the remaining cases we use the following consequence of the orthogonality relation: for $ u,u',u'' \in U_\kappa $ and $ a = a(t_1,t_2) $, we have
\begin{align} \label{eqn:orthogonality}
  \int_{K_0} \varphi(u)(ak) \, B_\kappa( \tau_\kappa(k)u', u'') \,dk = \int_{K_0} \varphi( \tau_\kappa(k) u)(a) \, B_\kappa( \tau_\kappa(k)u', u'') \,dk = \frac{ B_\kappa(u,u') }{2\kappa+1} \varphi(u'')(a).
\end{align}

\noindent
(ii) Write $ x = -z/t_2 $, $ y=t_1 $ and $ g = k_0(x,y) w_{\alpha_2} $. Then $ d^2 = (z/t_2)^2 +(1+t_1^2)^3 $ in Lemma \ref{lem:PK}.
By (\ref{eqn:f_gamma}), (\ref{eqn:K0_equiv}) and Lemma \ref{lem:PK} (iii), we have, for $ k \in K_0 \cong {\rm SO}(3) $,
\begin{align*}
  f_{s, u'} ( \gamma_0  \chi_{\alpha_2}(z) a(t_1,t_2) k)
& = \frac{ 6 \, (t_1^3 t_2)^{s+1} }{ \{ (z/t_2)^2 +(1+t_1^2)^3 \}^{(s+3)/2} } \sum_{i=1}^3 (ku')_i \, F_i,
\end{align*}
with $ (F_1,F_2,F_3) = \bigl( - (z/t_2) t_1 , \ t_1(1+t_1^2)^2, \ (z/t_2) t_1^2 \bigr) $,
where $ (ku')_i $ is the $i$-th component of $ ku' \in \C^3 $.
Since $ \sum_{i=1}^3 (ku')_i \, F_i = B_1(ku', u'') $ with $ u'' = \sum_{i=1}^3 F_i e_i $, (\ref{eqn:orthogonality}) with $ \kappa = 1 $ gives, for $ a = a(t_1,t_2) $,
\begin{align*}
 \int_{K_0} \varphi(u)(a k) f_{s, u'}( \gamma_0 \chi_{\alpha_2}(z) ak) \,dk
& = \frac{ 2 B_1(u,u') \, (t_1^3 t_2)^{s+1} }{ \{ (z/t_2)^2 +(1+t_1^2)^3 \}^{(s+3)/2} } \sum_{i=1}^3 F_i \, \varphi(e_i)(a).
\end{align*}
We apply Lemma \ref{lem:Mellin} with $ q =2 $ and $ (l,m,n) = (1,0,1), (0,2,1), (1,0,2) $ for $ i=1,2,3 $, respectively.
Since $ \GC(u)/\GR(u) = \GR(u+1) $ and $ \GC(u)/\GR(u+1) = \GR(u) $, we obtain the assertion.

\noindent
(iii) By (\ref{eqn:f_gamma}), (\ref{eqn:poly}), (\ref{eqn:K0_equiv}) and Lemma \ref{lem:PK} (iii), we have, with the same notation as in (ii),
\[
 f^{(\kappa)}_{s,u'} ( \gamma_0  \chi_{\alpha_2}(z) a(t_1,t_2) k)
 = \frac{ (t_1^3 t_2)^{s+1} }{ \{ (z/t_2)^2 +(1+t_1^2)^3 \}^{(s+\kappa+1)/2} } \, B_\kappa \bigl(  \tau_{\kappa}( k) u' ,  Q  \bigr),
\]
where $ Q $ is the image in $ U_\kappa $ of the polynomial $ \{ -(1+t_1^2)z_1-\tfrac{z}{t_2} z_2+ t_1(1+t_1^2) z_3 \}^\kappa $.
Hence, by (\ref{eqn:orthogonality}),
\begin{align*}
 Z(s, \varphi(u), f^{(\kappa)}_{s,u'})
& = \frac{ B_\kappa(u,u') }{2\kappa+1} \int_{\R} \int_{(\R_+)^2}  \psi(z) \, \frac{ (t_1^3 t_2)^{s+1} }{ \{ (z/t_2)^2 +(1+t_1^2)^3 \}^{(s+\kappa+1)/2} }
\\
& \times \varphi ( Q ) (a(t_1,t_2)) \, \frac{1}{t_1^6 t_2^4} \,dz \frac{dt_1}{t_1} \frac{dt_2}{t_2}.
\end{align*}
We expand the $\kappa$-th power:
\[
 \{ -(1+t_1^2)z_1-\tfrac{z}{t_2} z_2+ t_1(1+t_1^2) z_3 \}^\kappa
  = \sum_{l_1+l_2+l_3 = \kappa} \frac{\kappa!}{l_1! \, l_2! \, l_3!} (-1)^{l_1+l_2} \Bigl( \frac{z}{t_2} \Bigr)^{l_2} (1+t_1^2)^{l_1+l_3} t_1^{l_3} \, z_1^{l_1} z_2^{l_2} z_3^{l_3},
\]
and apply Lemma \ref{lem:Mellin} with $ (q,l,m,n) = (\kappa,l_2,l_1+l_3,l_3) $ to each term.
The total sign is $ (-1)^{l_1+l_2} (\sqrt{-1})^{l_1-l_3} (\sqrt{-1})^{l_2} = (\sqrt{-1})^{3\kappa-4l_3} = (-\sqrt{-1})^\kappa $.

\noindent
(iv) By (\ref{eqn:f_gamma}), (\ref{eqn:poly}), (\ref{eqn:K0_equiv}) and Lemma \ref{lem:PK} (iii), we have, with the same notation as in (ii),
\[
 f^{(\kappa,\kappa-1)}_{s,u'} ( \gamma_0  \chi_{\alpha_2}(z) a(t_1,t_2) k)
 = \frac{ (t_1^3 t_2)^{s+1} }{ \{ (z/t_2)^2 +(1+t_1^2)^3 \}^{(s+\kappa)/2} } \, B_\kappa \bigl(  \tau_{\kappa}( k) u' ,  Q'  \bigr),
\]
where $ Q' $ is the image in $ U_\kappa $ of the polynomial
\[
 \bigl( - \tfrac{z}{t_2} z_1z_3 - t_1^3 z_1z_2 + z_2z_3 \bigr) \{ -(1+t_1^2)z_1-\tfrac{z}{t_2} z_2+ t_1(1+t_1^2) z_3 \}^{\kappa-2}.
\]
Hence (\ref{eqn:orthogonality}) gives
\begin{align*}
 Z(s, \varphi(u), f^{(\kappa,\kappa-1)}_{s,u'})
& = \frac{ B_\kappa(u,u') }{2\kappa+1} \int_{\R} \int_{(\R_+)^2}  \psi(z) \, \frac{ (t_1^3 t_2)^{s+1} }{ \{ (z/t_2)^2 +(1+t_1^2)^3 \}^{(s+\kappa)/2} }
\\
& \times \varphi ( Q' ) (a(t_1,t_2)) \, \frac{1}{t_1^6 t_2^4} \,dz \frac{dt_1}{t_1} \frac{dt_2}{t_2}.
\end{align*}
We expand the $(\kappa-2)$-th power as in (iii), and apply Lemma \ref{lem:Mellin} with $ q = \kappa-1 $ to each term.
For the term with $ z_1^{l_1} z_2^{l_2} z_3^{l_3} $ in the expansion of the $(\kappa-2)$-th power, we take
\[
  (l,m,n) = (l_2+1, \, l_1+l_3, \, l_3), \qquad (l_2, \, l_1+l_3, \, l_3+3), \qquad (l_2, \, l_1+l_3, \, l_3)
\]
for the three terms $ - \frac{z}{t_2} z_1z_3 $, $ - t_1^3 z_1z_2 $ and $ z_2z_3 $ of the first factor, respectively.
In each case the total sign is $ (-\sqrt{-1})^{\kappa-1} $, and we obtain the assertion.
\epf

%%%%%%%%%%%%%%%%%%%%%%%%%%%%%%%%%%%%%%%%%%%%%%%%%%%
\section{Evaluation of the zeta integrals}
%%%%%%%%%%%%%%%%%%%%%%%%%%%%%%%%%%%%%%%%%%%%%%%%%%%

In this section we evaluate the zeta integrals for the sections defined in \S \ref{subsec:sections}, by using Proposition \ref{prop:zeta_Barnes} and the formulas for Barnes integrals in \S 2.
In the proofs we assume that $ {\rm Re}(s) $ is sufficiently large; the results are valid for all $s$ by the meromorphic continuation.

\subsection{The spherical case}

\begin{thm} \label{thm:sph}
Let $ \pi = \pi_{(\nu_1,\nu_2,\nu_3),(0,0,0)} $ with $ \nu_1+\nu_2+\nu_3 = 0 $ and $ \varphi : U_0 \to {\mathcal W}(\pi,\psi) $ the $K_0$-homomorphism in Proposition \ref{prop:Whittaker} {\rm (i)}. Then
\[
  Z(s,\varphi(1), f_s^{\circ}) = \frac{1}{4} \cdot \frac{ L(s,\pi,\Ad) }{ \GR(s+1) \GR(2s) \GR(3s) }.
\]
\end{thm}

\bpf
By Proposition \ref{prop:zeta_Barnes} (i), it suffices to show
\[
  J(V_{\nu};0,0;0,0) = \frac{ L(s,\pi,\Ad) }{ \GR(2s) \GR(3s) }.
\]
This follows immediately from Corollary \ref{crl:transfer}, in view of $ V_{\nu} = V_{\nu,0} $, $ \nu_1+\nu_2+\nu_3 = 0 $ and (\ref{eqn:L_ps}).
\epf

%%%%%%%%%%%%%%%%%%%%%%%%%%%%
\subsection{The non-spherical case}

\begin{thm} \label{thm:ns}
Let $ \pi = \pi_{(\nu_1,\nu_2,\nu_3),(1,0,0)} $ with $ \nu_1+\nu_2+\nu_3 = 0 $ and $ \varphi : U_1 \to {\mathcal W}(\pi,\psi) $ the $K_0$-homomorphism in Proposition \ref{prop:Whittaker} {\rm (ii)}.
For $ u,u' \in U_1 $, we have
\[
  Z(s,\varphi(u), f_{s,u'}) = \frac{B_1(u,u')}{6} \cdot \frac{ L(s,\pi,\Ad) }{ \GR(s+3) \GR(2s) \GR(3s) }.
\]
\end{thm}

\bpf
We put
\[
  Z_{\rm ns}(s) = -\sqrt{-1} \, J(V_{1}; 1,1;2,1) + J(V_2; 0,2; 1,1) + \sqrt{-1} \, J(V_3; 1,1; 1,2).
\]
By Proposition \ref{prop:zeta_Barnes} (ii), it suffices to show
\begin{align} \label{eqn:ns_goal}
  Z_{\rm ns}(s) = \frac{1}{3} \cdot \frac{ L(s,\pi,\Ad) }{ \GR(2s) \GR(3s) }.
\end{align}
First we write $ Z_{\rm ns}(s) $ as a single integral. Let
\begin{align*}
  \Omega(s_1,s_2,w)
& =  \GR(s-s_1-s_2) \GR(w-s_1-1) \GR(2s-w-s_2-1)
\\
& \times \frac{ \GR(s+w-2s_2)  \GR(3s-w-2s_1) }{ \GR(4s-2s_1-2s_2)} \, \GR(s_1+\nu_1+1) \GR(s_1+\nu_2) \GR(s_1+\nu_3)
\\
& \times \frac{ \GR(s_2-\nu_1+1)\GR(s_2-\nu_2)\GR(s_2-\nu_3)}{\GR(s_1+s_2+2)}.
\end{align*}
We write the three terms of $ Z_{\rm ns}(s) $ in the form (\ref{eqn:def_J}) with $h=1$, and
substitute $ s_1 \to s_1+1 $ in the first term, $ w \to w+1 $ in the second term, and $ (s_2,w) \to (s_2+1,w+1) $ in the third term.
Then, by (\ref{eqn:Gamma_shift}),
\[
  Z_{\rm ns}(s) = \frac{1}{(2\pi)^3} \cdot \bi{3} \int_{s_1,s_2,w} \Omega(s_1,s_2,w) P(s_1,s_2,w) \,ds_1ds_2dw
\]
with
\begin{align*}
 P(s_1,s_2,w) & =  (2s-w-s_2-1)(s_1+\nu_2)(s_1+\nu_3) + (w-s_1-1)(2s-w-s_2-1)(s_1+s_2) \\
& + (w-s_1-1)(s_2-\nu_2)(s_2-\nu_3).
\end{align*}
Since
\begin{align*}
 P(s_1,s_2,w) & = (w+\nu_3-1) (2s-w-s_2-1) (s_1+\nu_2) + (2s-w-\nu_3-1) (w-s_1-1) (s_2-\nu_2),
\end{align*}
by (\ref{eqn:Gamma_shift}), we get
\begin{align} \label{eqn:ns_Z12}
   Z_{\rm ns}(s) = \frac{1}{2\pi} (Z_1+Z_2),
\end{align}
where
\begin{align*}
 Z_1 & =  \bi{3} \int_{s_1,s_2,w} (w+\nu_3-1) \, \GR(s-s_1-s_2) \GR(w-s_1-1) \GR(2s-w-s_2+1)
\\
&  \times  \frac{ \GR(s+w-2s_2)  \GR(3s-w-2s_1) }{ \GR(4s-2s_1-2s_2)} \, \GR(s_1+\nu_1+1) \GR(s_1+\nu_2+2) \GR(s_1+\nu_3)
\\
& \times \frac{ \GR(s_2-\nu_1+1)\GR(s_2-\nu_2)\GR(s_2-\nu_3)}{\GR(s_1+s_2+2)} \,ds_1 ds_2 dw,
\\
 Z_2 & =  \bi{3} \int_{s_1,s_2,w}  (2s-w-\nu_3-1) \, \GR(s-s_1-s_2) \GR(w-s_1+1) \GR(2s-w-s_2-1)
\\
&  \times  \frac{ \GR(s+w-2s_2) \GR(3s-w-2s_1) }{ \GR(4s-2s_1-2s_2)} \, \GR(s_1+\nu_1+1) \GR(s_1+\nu_2) \GR(s_1+\nu_3)
\\
& \times \frac{ \GR(s_2-\nu_1+1)\GR(s_2-\nu_2+2)\GR(s_2-\nu_3)}{\GR(s_1+s_2+2)} \,ds_1 ds_2 dw.
\end{align*}

We compute $ Z_1 $ and $ Z_2 $ in the same way as in the proof of Proposition \ref{thm:transfer}.
After the substitution $ s_2 \to -s_2 $, the integrals over $ s_2 $ are the integrals $ I_2(a,b,c,d;\alpha,\beta,\gamma,\delta) $ with
\begin{align*}
 (a,b,c,d) & = (2s-w+1,  \, s-s_1,  \, s+w,  \, 4s-2s_1), \\
 (\alpha, \beta, \gamma, \delta) & = (-\nu_1+1,  \, -\nu_2,  \, -\nu_3,  \, s_1+2)
\end{align*}
for $ Z_1 $, and
\begin{align*}
 (a,b,c,d) & = (2s-w-1,  \, s-s_1,  \, s+w,  \, 4s-2s_1), \\
 (\alpha, \beta, \gamma, \delta) & = (-\nu_1+1,  \, -\nu_2+2,  \, -\nu_3,  \, s_1+2)
\end{align*}
for $ Z_2 $, and the condition $ a+b +c + \alpha + \beta + \gamma = d +\delta $ of Lemma \ref{lem:I_2} is satisfied in both cases because of $ \nu_1+\nu_2+\nu_3 = 0 $.
We apply Lemma \ref{lem:I_2} and replace the variable $x$ there by $ -x $.
For $ Z_1 $, the factors $ \GR(3s-w-2s_1) $, $ \GR(s_1+\nu_1+1) $ and $ \GR(s_1+\nu_2+2) $ cancel, and we get
\begin{align*}
 Z_1 & = \bi{4} \int_{s_1,w,x,y} (w+\nu_3-1) \, \frac{ \GR(w-s_1-1) \GR(s_1+\nu_3) \GR(2s-w-\nu_3+1) }{ \GR( s+w-s_1-1) }
\\
& \times  \GR(-x+s-s_1) \GR(-x+ s+w-\nu_3) \GR(x-\nu_1+1) \GR(x-\nu_2)
\\
& \times \GR(-x+y+s+w) \GR(y+2s-w+1) \GR(y+s_1-\nu_3+1)
\\
& \times \frac{ \GR(-y-\nu_1+1) \GR(-y-\nu_2) \GR(x-y-s_1-1) }{
  \GR(-x+y+3s-\nu_3+1) \GR(x-y+\nu_3+1) } \, ds_1 dw dx dy.
\end{align*}
Next we apply Barnes' second lemma for $ \int_{s_1} $. The integral $ Z_2 $ is computed in the same way, followed by the substitution $ y \to y+2 $.
Then, by (\ref{eqn:Gamma_shift}), we obtain
\[
  Z_i = \frac{1}{2\pi \, \GR(s)} \cdot \bi{3} \int_{w,x,y} p_i(w,x,y) \, \frac{ \GR(x-y+\nu_3-1) }{ \GR(x-y+\nu_3+1) } \, \Psi(w,x,y) \,dw dx dy \qquad (i=1,2)
\]
with $ p_1 = (w+x-1)(-y-\nu_1-1) $, $ p_2 = (x-\nu_2)(w+y-\nu_3) $ and
\begin{align*}
 \Psi(w,x,y) & = \GR(w+\nu_3+1) \GR(2s-w-\nu_3+1) \GR(x-\nu_1+1) \GR(x-\nu_2) \GR(x-\nu_3)
\\
&  \times \frac{  \GR(s-x+\nu_3) \GR(s+w-x-\nu_3)  }{ \GR(w+x+1)   } \, \GR(y+2s-w+1) \GR(w+y-\nu_3)
\\
&  \times  \frac{ \GR(s-x+y-\nu_3+1) \GR(-y-\nu_1-1) \GR(-y-\nu_2) }{ \GR(3s-x+y-\nu_3+1 ) }.
\end{align*}
Since $ \nu_1+\nu_2+\nu_3 = 0 $, we have
\[
   p_1 + p_2 = (w+x-1)(-y-\nu_1-1) + (x-\nu_2)(w+y-\nu_3) = (w+\nu_2-1) (x-y+\nu_3-1),
\]
and $ (x-y+\nu_3-1) \GR(x-y+\nu_3-1) = 2\pi \, \GR(x-y+\nu_3+1) $. Therefore
\[
  Z_1 + Z_2 = \frac{1}{\GR(s)} \cdot \bi{3} \int_{w,x,y} (w+\nu_2-1) \, \Psi(w,x,y) \, dw dx dy.
\]
Finally we apply Barnes' second lemma for $ \int_y $. Then, by (\ref{eqn:Gamma_shift}) and (\ref{eqn:ns_Z12}), we obtain
\begin{align*}
 Z_{\rm ns}(s)
& = \frac{1}{ \GR(s)\GR(2s) } \cdot \bi{2} \int_{w,x} \GR(w+\nu_1) \GR(w+\nu_2+1) \GR(w+\nu_3+1)
\\
& \times \frac{ \GR(x-\nu_1+1) \GR(x-\nu_2) \GR(x-\nu_3)}{  \GR(w+x+1)}
\\
& \times \GR(s-x+\nu_1+1) \GR(s-x+\nu_2) \GR(s-x+\nu_3)
\\
& \times \frac{ \GR(2s-w-\nu_1) \GR(2s-w-\nu_2+1)\GR(2s-w-\nu_3+1) }{   \GR(3s-x-w+1) } \,dw dx.
\end{align*}
In the notation of \S \ref{subsec:RS}, this means
\begin{align} \label{eqn:ns_RS}
   Z_{\rm ns}(s) = \frac{1}{ \GR(s) \GR(2s) } R(V_{\mu,1}, V_{\mu',1})
\end{align}
with $ \mu = (\nu_1,\nu_2+1,\nu_3+1) $ and $ \mu' = (\nu_1+1,\nu_2,\nu_3) $.
Since $ \mu^{\vee} = (1-\nu_1,-\nu_2,-\nu_3) $ and $ |\mu^{\vee}|+|\mu'| = 2 $, we can use Proposition \ref{prop:RS} to find
\begin{align*}
 R(V_{\mu,1}, V_{\mu',1})
& = \frac{ \GR(s+2) }{ \GR(3s+2) } \, \GR(s)^2 \, \GR(s+\nu_2-\nu_3) \GR(s+\nu_3-\nu_2) \\
& \times \prod_{j=2,3} \GR(s+\nu_1-\nu_j+1) \GR(s+\nu_j-\nu_1+1) \\
& = \frac{ \GR(s) }{ 3 \, \GR(3s) } L(s,\pi,\Ad).
\end{align*}
This proves (\ref{eqn:ns_goal}).
\epf

%%%%%%%%%%%%%%%%%%%%%%%%%%%%
\subsection{The case of generalized principal series (i)} \label{subsec:gps}

\begin{thm} \label{thm:gps}
Let $ \pi = \pi_{(\nu_1,\kappa),(\nu_2,\delta)} $ with $ \kappa \ge 2 $ and $ 2\nu_1+\nu_2 = 0 $, and $ \varphi : U_\kappa \to {\mathcal W}(\pi,\psi) $ the $K_0$-homomorphism in Proposition \ref{prop:Whittaker} {\rm (iii)}.
For $ u,u' \in U_\kappa $, we have
\[
  Z(s,\varphi(u), f^{(\kappa)}_{s,u'}) = \frac{ (-\sqrt{-1})^\kappa B_\kappa(u,u')}{4(2\kappa+1)} \cdot \frac{ L(s,\pi,\Ad) }{ \GR(s+\kappa+1) \GR(2s) \GR(3s+\kappa) }.
\]
\end{thm}

\bpf
By Proposition \ref{prop:zeta_Barnes} (iii), it suffices to show
\begin{align} \label{eqn:gps_goal}
  \sum_{l_1+l_2+l_3 = \kappa}  \frac{\kappa!}{l_1! \, l_2! \, l_3!} J_{(l_1,l_2,l_3)}(s) = \frac{ L(s,\pi_{(\nu_1,\kappa),(\nu_2,\delta)},\Ad) }{ \GR(2s) \GR(3s+\kappa) }.
\end{align}
We prove (\ref{eqn:gps_goal}), as an identity of Barnes integrals, for all integers $ \kappa \ge 0 $ and $ \nu_1,\nu_2 \in \C $ with $ 2\nu_1+\nu_2 = 0 $.
Here the integrals $ J_{(l_1,l_2,l_3)}(s) $ are defined by the same formula for $ \kappa = 0,1 $, and
we denote by $ L(s,\pi_{(\nu_1,\kappa),(\nu_2,\delta)},\Ad) $ the right hand side of (\ref{eqn:L_gps}) also for $ \kappa=0,1 $.
These cases are used in the proof of Theorem \ref{thm:kk1}.

Recall that
\begin{align*}
 V_{(l_1,l_2,l_3)} (s_1,s_2)
 = \GC(s_1+\nu_1+\tfrac{\kappa-1}{2})  \GC(s_2-\nu_1+\tfrac{\kappa-1}{2})
  \frac{\GR(s_1+\nu_2+l_1) \GR(s_2-\nu_2+l_3)}{ \GR(s_1+s_2+l_1+l_3) }.
\end{align*}
We use this notation for all $ (l_1,l_2,l_3) \in (\Z_{\ge 0})^3 $; it does not depend on $ l_2 $.
For $ 0 \le i \le \kappa $, we put
\begin{align*}
 \mu^{(i)} & = (\nu_1-\tfrac{\kappa+1}{2}+i, \ \nu_1-\tfrac{\kappa-1}{2}+i, \ \nu_2),
\\
 h_i(w) & = (w+\nu_1-\tfrac{\kappa+1}{2}+i)_{\kappa-i} \, (2s-w-\nu_1+\tfrac{\kappa-1}{2}-i)_i.
\end{align*}
Since $ 2\nu_1+\nu_2 = 0 $, we have $ |\mu^{(i)}| = 2i-\kappa $, and (\ref{eqn:def_V}) gives
\begin{align} \label{eqn:gps_Vmu}
 V_{\mu^{(i)},0}(s_1,s_2) = \GC(s_1+\nu_1-\tfrac{\kappa+1}{2}+i) \GC(s_2-\nu_1+\tfrac{\kappa-1}{2}-i) \frac{ \GR(s_1+\nu_2) \GR(s_2-\nu_2) }{ \GR(s_1+s_2) }.
\end{align}

First we show
\begin{align} \label{eqn:gps_regroup}
  \sum_{l_1+l_2+l_3 = \kappa}  \frac{\kappa!}{l_1! \, l_2! \, l_3!} J_{(l_1,l_2,l_3)}(s) = \frac{1}{(2\pi)^\kappa} \sum_{i=0}^\kappa \binom{\kappa}{i} J(V_{\mu^{(i)},0};\kappa,0;2\kappa-2i,2i; h_i),
\end{align}
which corresponds to (\ref{eqn:ns_Z12}) in the non-spherical case.
By Lemma \ref{lem:elementary} (iv) and (\ref{eqn:J_2fold}), we have
\begin{align} \label{eqn:gps_Hermite}
 J_{(l_1,l_2,l_3)}(s) = \sum_{N+2R = l_2} \frac{l_2!}{N! \, R!} \Bigl(- \frac{1}{4\pi} \Bigr)^R J(V_{(l_1,0,l_3)}; N, l_1+l_3; l_1,l_3).
\end{align}
Let us compute $ J(V_{\mu^{(i)},0};\kappa,0;2\kappa-2i,2i; h_i) $.
We put
\[
  X = s_1+\nu_1-\tfrac{\kappa+1}{2}+i, \qquad Y = \tfrac12(w-s_1), \qquad X' = s_2-\nu_1+\tfrac{\kappa-1}{2}-i, \qquad Y' = \tfrac12 (2s-w-s_2).
\]
Then $ h_i(w) = (X+2Y)_{\kappa-i} (X'+2Y')_i $. By Lemma \ref{lem:elementary} (iii) and (\ref{eqn:Gamma_shift}) we have
\begin{align*}
& h_i(w) \, \GC(X) \GC(X') \GR(w-s_1) \GR(2s-w-s_2)
\\
& = \sum \frac{ (\kappa-i)! \, i! }{ n! \, m! \, r! \, n'! \, m'! \, r'! } (-1)^{r+r'} 2^{m+m'} (2\pi)^{n+n'} \pi^{m+r+m'+r'}
\\
& \times \GC(X+n) \GC(X'+n') \GR(w-s_1+2m+2r) \GR(2s-w-s_2+2m'+2r'),
\end{align*}
where the sum is taken over the non-negative integers satisfying $ n+m+2r = \kappa-i $ and $ n'+m'+2r' = i $.
For each term we carry out the integration over $w$ in (\ref{eqn:def_J}) by Barnes' first lemma:
\begin{align*}
& \bi{} \int_w \GR(w-s_1+2M) \GR(2s-w-s_2+2M')
\\
& \qquad \times \frac{  \GR(s+w-2s_2+2i) \GR(3s-w-2s_1+2\kappa-2i) }{ \GR(4s-2s_1-2s_2+2\kappa)} \,dw
\\
& = \frac{ \GR(2s-s_1-s_2+2M+2M') \GR(3s-3s_1+2\kappa-2i+2M) \GR(3s-3s_2+2i+2M') }{ \GR(6s-3s_1-3s_2+2\kappa+2M+2M') }
\end{align*}
with $ M = m+r $ and $ M' = m'+r' $.
Then we substitute $ s_1 \to s_1+m+2r $ and $ s_2 \to s_2+m'+2r' $.
By this substitution $ \GC(X+n) \GC(X'+n') $ becomes $ \GC(s_1+\nu_1+\tfrac{\kappa-1}{2}) \GC(s_2-\nu_1+\tfrac{\kappa-1}{2}) $.
Since $ \kappa-(m+2r)-(m'+2r') = n+n' $, the term becomes
\[
  J( V_{(m+2r,0,m'+2r')}; n+n', m+m'; m+2n, m'+2n')
\]
in view of (\ref{eqn:gps_Vmu}) and (\ref{eqn:J_2fold}).
The powers of $2$ and $ \pi $ are combined into $ (2\pi)^{\kappa} (4\pi)^{-r-r'} $, and therefore
\begin{align*}
&  \frac{1}{(2\pi)^\kappa} \sum_{i=0}^\kappa \binom{\kappa}{i} J(V_{\mu^{(i)},0};\kappa,0;2\kappa-2i,2i; h_i)
\\
& = \sum \frac{ \kappa! }{ n! \, n'! \, m! \, m'! \, r! \, r'! } \Bigl(- \frac{1}{4\pi} \Bigr)^{r+r'} J( V_{(m+2r,0,m'+2r')}; n+n', m+m'; m+2n, m'+2n'),
\end{align*}
where the sum is taken over the non-negative integers satisfying $ n+n'+m+m'+2r+2r' = \kappa $.
By Lemma \ref{lem:elementary} (ii), applied to $ V_{(m+2r,0,m'+2r')} $ and to the last two Gamma factors in (\ref{eqn:J_2fold}), we have
\begin{align*}
 \sum_{r+r' = R} \frac{R!}{r! \, r'!} V_{(m+2r,0,m'+2r')} & = V_{(m,0,m')},
\\
 \sum_{n+n' = N} \frac{N!}{n! \, n'!} J(V; N, c_2; m+2n, m'+2n') & = J(V;N,c_2; m,m').
\end{align*}
Hence the sum is equal to
\[
  \sum_{m+m'+N+2R = \kappa} \frac{ \kappa! }{ m! \, m'! \, N! \, R! } \Bigl(- \frac{1}{4\pi} \Bigr)^{R} J( V_{(m,0,m')}; N, m+m'; m, m').
\]
By (\ref{eqn:gps_Hermite}) with $ (l_1,l_2,l_3) = (m,N+2R,m') $ this is the left hand side of (\ref{eqn:gps_regroup}).

Next we apply Proposition \ref{thm:transfer} to the right hand side of (\ref{eqn:gps_regroup}).
Since $ |\mu^{(i)}| = 2i-\kappa $, the parameters
\[
  (\mu,\la; c_1,c_2;c_3,c_4) = (\mu^{(i)},0;\kappa,0;2\kappa-2i,2i)
\]
satisfy the condition of the proposition.
Hence
\begin{align*}
  J(V_{\mu^{(i)},0};\kappa,0;2\kappa-2i,2i; h_i) = \frac{1}{\GR(s+\kappa) \GR(2s) } R(V_{\mu^{(i)},0}, V_{\mu^{(i)}+\kappa,\kappa}; h_i).
\end{align*}
By (\ref{eqn:gps_Vmu}) and (\ref{eqn:def_V}) we have
\begin{align*}
 V_{\mu^{(i)},0}(w,x) & = \GC(w+\nu_1-\tfrac{\kappa+1}{2}+i) \GC(x-\nu_1+\tfrac{\kappa-1}{2}-i) \frac{ \GR(w+\nu_2) \GR(x-\nu_2) }{ \GR(w+x) },
\\
 V_{\mu^{(i)}+\kappa,\kappa}(s-x,2s-w) & = \GC(s-x+\nu_1+\tfrac{\kappa-1}{2}+i) \GC(2s-w-\nu_1+\tfrac{\kappa-1}{2}-i) \\
 & \times \frac{ \GR(s-x+\nu_2+\kappa) \GR(2s-w-\nu_2) }{ \GR(3s-x-w+\kappa) }.
\end{align*}
Since
\[
  h_i(w) \, \GC(w+\nu_1-\tfrac{\kappa+1}{2}+i) \GC(2s-w-\nu_1+\tfrac{\kappa-1}{2}-i) = (2\pi)^\kappa \, \GC(w+\nu_1+\tfrac{\kappa-1}{2}) \GC(2s-w-\nu_1+\tfrac{\kappa-1}{2})
\]
by (\ref{eqn:Gamma_shift}), we obtain, for $ 0 \le i \le \kappa $,
\begin{align} \label{eqn:gps_transfer}
\begin{split}
& \frac{ \GR(s+\kappa) \GR(2s) }{(2\pi)^\kappa} \, J(V_{\mu^{(i)},0};\kappa,0;2\kappa-2i,2i; h_i) \\
& = \bi{2} \int_{w,x} \GC(w+\nu_1+\tfrac{\kappa-1}{2}) \GC(2s-w-\nu_1+\tfrac{\kappa-1}{2}) \, \frac{ \GR(w+\nu_2) \GR(x-\nu_2) }{ \GR(w+x) }
\\
& \times \GC(x-\nu_1+\tfrac{\kappa-1}{2}-i) \GC(s-x+\nu_1+\tfrac{\kappa-1}{2}+i) \, \frac{ \GR(s-x+\nu_2+\kappa) \GR(2s-w-\nu_2) }{ \GR(3s-x-w+\kappa) } \,dwdx.
\end{split}
\end{align}

Finally we take the sum over $i$. By (\ref{eqn:Gamma_shift}) and Lemma \ref{lem:elementary} (i),
\begin{align*}
 & \sum_{i=0}^\kappa \binom{\kappa}{i} \GC(x-\nu_1+\tfrac{\kappa-1}{2}-i) \GC(s-x+\nu_1+\tfrac{\kappa-1}{2}+i)
\\
& = \frac{1}{(2\pi)^\kappa} \sum_{i=0}^\kappa \binom{\kappa}{i} (x-\nu_1-\tfrac{\kappa+1}{2})_{\kappa-i} \, (s-x+\nu_1+\tfrac{\kappa-1}{2})_i \, \GC(x-\nu_1-\tfrac{\kappa+1}{2}) \GC(s-x+\nu_1+\tfrac{\kappa-1}{2}) \\
& = \frac{ (s-1)_\kappa }{(2\pi)^\kappa}  \GC(x-\nu_1-\tfrac{\kappa+1}{2}) \GC(s-x+\nu_1+\tfrac{\kappa-1}{2}).
\end{align*}
Hence (\ref{eqn:gps_regroup}) and (\ref{eqn:gps_transfer}) imply
\begin{align} \label{eqn:gps_RS}
  \sum_{l_1+l_2+l_3 = \kappa}  \frac{\kappa!}{l_1! \, l_2! \, l_3!} J_{(l_1,l_2,l_3)}(s) = \frac{ (s-1)_\kappa }{(2\pi)^\kappa \GR(s+\kappa) \GR(2s) } R(V_{\mu,0},V_{\mu',\kappa})
\end{align}
with $ \mu = (\nu_1+\tfrac{\kappa-1}{2}, \, \nu_1+\tfrac{\kappa+1}{2}, \, \nu_2) $ and $ \mu' = (\nu_1+\tfrac{\kappa-1}{2}, \, \nu_1+\tfrac{\kappa+1}{2}, \, \nu_2+\kappa) $. Indeed,
\begin{align*}
 V_{\mu,0}(w,x) & = \GC(w+\nu_1+\tfrac{\kappa-1}{2}) \GC(x-\nu_1-\tfrac{\kappa+1}{2}) \frac{ \GR(w+\nu_2) \GR(x-\nu_2) }{ \GR(w+x) },
\\
 V_{\mu',\kappa}(s-x,2s-w) & = \GC(s-x+\nu_1+\tfrac{\kappa-1}{2}) \GC(2s-w-\nu_1+\tfrac{\kappa-1}{2}) \\
 & \times \frac{ \GR(s-x+\nu_2+\kappa) \GR(2s-w-\nu_2) }{ \GR(3s-x-w+\kappa) }.
\end{align*}
We have $ \mu^{\vee} = (-\nu_1-\tfrac{\kappa-1}{2}, \, -\nu_1-\tfrac{\kappa+1}{2}, \, -\nu_2) $ and $ |\mu^{\vee}| + |\mu'| = \kappa $. Therefore Proposition \ref{prop:RS} gives
\begin{align*}
 R(V_{\mu,0},V_{\mu',\kappa}) & = \frac{ \GR(s-1) \GR(s)^2 \GR(s+1) \GR(s+\kappa) }{ \GR(3s+\kappa) } \\
 & \times \GC(s+\nu_1-\nu_2+\tfrac{\kappa-1}{2}) \GC(s-\nu_1+\nu_2+\tfrac{\kappa-1}{2}).
\end{align*}
Since $ (2\pi)^{-\kappa} (s-1)_\kappa \GR(s-1) \GR(s) =  (2\pi)^{-\kappa} (s-1)_\kappa \GC(s-1) = \GC(s+\kappa-1) $,
the right hand side of (\ref{eqn:gps_RS}) is equal to that of (\ref{eqn:gps_goal}) by (\ref{eqn:L_gps}).
This proves (\ref{eqn:gps_goal}).
\epf

%%%%%%%%%%%%%%%%%%%%%%%%%%%%
\subsection{The case of generalized principal series (ii)} \label{subsec:kk1}

In this subsection we evaluate the zeta integrals for the sections $ f^{(\kappa,\kappa-1)}_{s,u'} \in I_{\ve}(s) $ with $ \ve \equiv \kappa-1 \pmod 2 $.

\begin{thm} \label{thm:kk1}
Let $ \pi = \pi_{(\nu_1,\kappa),(\nu_2,\delta)} $ with $ \kappa \ge 2 $ and $ 2\nu_1+\nu_2 = 0 $, and $ \varphi : U_\kappa \to {\mathcal W}(\pi,\psi) $ the $K_0$-homomorphism in Proposition \ref{prop:Whittaker} {\rm (iii)}.
For $ u,u' \in U_\kappa $, we have
\[
  Z(s,\varphi(u), f^{(\kappa,\kappa-1)}_{s,u'}) = \frac{ (-\sqrt{-1})^{\kappa-1} B_\kappa(u,u')}{8(2\kappa+1)} \cdot \frac{ L(s,\pi,\Ad) }{ \GR(s+\kappa) \GR(2s) \GR(3s+\kappa+1) }.
\]
\end{thm}

\bpf
By Proposition \ref{prop:zeta_Barnes} (iv), it suffices to show
\begin{align} \label{eqn:kk1_goal}
  \sum_{l_1+l_2+l_3 = \kappa-2} \frac{(\kappa-2)!}{l_1! \, l_2! \, l_3!} \bigl( J^{(1)}_l(s) + J^{(2)}_l(s) + J^{(3)}_l(s) \bigr) = \frac{ L(s,\pi,\Ad) }{ 2 \, \GR(2s) \GR(3s+\kappa+1) }.
\end{align}
In contrast to the previous cases, we do not need a new identity of Barnes integrals:
we reduce (\ref{eqn:kk1_goal}) to (\ref{eqn:gps_goal}) with $\kappa$ and $s$ replaced by $ \kappa-2 $ and $ s+1 $.
This reflects the product structure (\ref{eqn:product}) of the sections $ f^{(\kappa,\kappa-1)}_{s,u} $.

Since $ {\rm Re}(s) $ is sufficiently large, the paths of integration below can be shifted without crossing the poles of the integrands.
For $ l = (l_1,l_2,l_3) $ with $ l_1+l_2+l_3 = \kappa-2 $ we consider the function
\begin{align*}
  \Phi_l(s_1,s_2) & = V_{(l_1+1,l_2,l_3+1)}(s_1,s_2) \, \frac{ \GC(s-s_1-s_2-1) }{ \GR(s-s_1-s_2-l_2) } \\
  & \times \frac{ \GR(2s-s_1-s_2+l_1+l_3) \GR(3s-3s_1+l_1) \GR(3s-3s_2+l_3) }{ \GR(6s-3s_1-3s_2+l_1+l_3) }.
\end{align*}
Since $ \GC(\sigma) = (2\pi)^{-1} (\sigma-1) \GC(\sigma-1) $, the integrand of $ J^{(1)}_l(s) $ is $ (2\pi)^{-1} (s-s_1-s_2-1) \Phi_l(s_1,s_2) $.
Similarly, the integrand of $ J^{(2)}_l(s) $ is obtained from $ (2\pi)^{-1} (s_2-\nu_1+\tfrac{\kappa-1}{2}) \Phi_l(s_1,s_2) $ by the substitution $ s_2 \to s_2-1 $,
and the integrand of $ J^{(3)}_l(s) $ is obtained from $ (2\pi)^{-1} (s_1+\nu_1+\tfrac{\kappa-1}{2}) \Phi_l(s_1,s_2) $ by the substitution $ s_1 \to s_1-1 $.
Since $ (s-s_1-s_2-1) + (s_2-\nu_1+\tfrac{\kappa-1}{2}) + (s_1+\nu_1+\tfrac{\kappa-1}{2}) = s+\kappa-2 $, we get
\begin{align} \label{eqn:kk1_sum}
  J^{(1)}_l(s) + J^{(2)}_l(s) + J^{(3)}_l(s) = \frac{s+\kappa-2}{2\pi} \cdot \bi{2} \int_{s_1,s_2} \Phi_l(s_1,s_2) \,ds_1ds_2.
\end{align}
Now we substitute $ (s_1,s_2) \to (s_1-1,s_2-1) $ in the last integral. Then $ \Phi_l(s_1-1,s_2-1) $ is
\begin{align*}
  & \GC(s_1+\nu_1+\tfrac{\kappa-3}{2}) \GC(s_2-\nu_1+\tfrac{\kappa-3}{2}) \frac{ \GR(s_1+\nu_2+l_1) \GR(s_2-\nu_2+l_3) }{ \GR(s_1+s_2+l_1+l_3) } \, \frac{ \GC(s+1-s_1-s_2) }{ \GR(s+2-s_1-s_2-l_2) } \\
  & \times \frac{ \GR(2(s+1)-s_1-s_2+l_1+l_3) \GR(3(s+1)-3s_1+l_1) \GR(3(s+1)-3s_2+l_3) }{ \GR(6(s+1)-3s_1-3s_2+l_1+l_3) }.
\end{align*}
This is the integrand of $ J_{(l_1,l_2,l_3)}(s+1) $ in Proposition \ref{prop:zeta_Barnes} (iii) with $ \kappa $ replaced by $ \kappa-2 $ and with the same $ \nu_1 $ and $ \nu_2 $.
Therefore (\ref{eqn:gps_goal}) for $ \kappa-2 \ge 0 $ and (\ref{eqn:kk1_sum}) imply
\begin{align*}
 & \sum_{l_1+l_2+l_3 = \kappa-2} \frac{(\kappa-2)!}{l_1! \, l_2! \, l_3!} \bigl( J^{(1)}_l(s) + J^{(2)}_l(s) + J^{(3)}_l(s) \bigr) \\
  & = \frac{s+\kappa-2}{2\pi} \cdot \frac{ \GR(s+1) \GR(s+2) \GC(s+\kappa-2) \GC(s+\nu_1-\nu_2+\tfrac{\kappa-1}{2}) \GC(s-\nu_1+\nu_2+\tfrac{\kappa-1}{2}) }{ \GR(2s+2) \GR(3s+\kappa+1) } \\
  & = \frac{ L(s,\pi,\Ad) }{ 2 \, \GR(2s) \GR(3s+\kappa+1) }.
\end{align*}
Here we used $ (2\pi)^{-1}(s+\kappa-2) \GC(s+\kappa-2) = \GC(s+\kappa-1) $ and $ \GR(s+2)/\GR(2s+2) = \GR(s)/ (2 \, \GR(2s)) $.
This proves (\ref{eqn:kk1_goal}).
\epf

%%%%%%%%%%%%%%%%%%%%%%%%%%%%%%%%%%%%%%%%%%%%%%%%%%%
\section{Intertwining operators and normalizing factors}
%%%%%%%%%%%%%%%%%%%%%%%%%%%%%%%%%%%%%%%%%%%%%%%%%%%

In this section we compute the intertwining operator (\ref{eqn:def_M}) on the sections defined in \S \ref{subsec:sections},
and prove Theorem \ref{thm:test}.

\subsection{The intertwining operator} \label{subsec:intertwining}

Let $ w_{\alpha_1} $ and $ w_{\alpha_2} $ be the elements of $K$ defined in \S \ref{subsec:G}, and put
\[
  w_0 = w_{\alpha_2} w_{\alpha_1} w_{\alpha_2} w_{\alpha_1} w_{\alpha_2} = \iota \Bigl( \begin{pmatrix} 0 & 0 & 1 \\ 0 & 1 & 0 \\ -1 & 0 & 0 \end{pmatrix} \Bigr) \in K_0.
\]
The element $ w_0 $ represents the reflection with respect to the highest root $ 3\alpha_1+2\alpha_2 $.
We have $ \Ad(w_0) H_2 = -H_2 $ and $ w_0^{-1} \, \ell(g) \, w_0 = \ell( (\det g)^{-1} g ) $ for $ g \in {\rm GL}_2(\R) $, so that
$ \det m(w_0^{-1} p w_0) = \det m(p)^{-1} $ for $ p \in M $,
and $ w_0^{-1} U w_0 $ is the unipotent radical of the parabolic subgroup opposite to $P$.

For $ f \in I_{\ve}(s) $ we define
\[
   (M(s)f)(x) = \int_{U} f(w_0^{-1} u x) \,du \qquad (x \in G).
\]
Here we normalize the Haar measure $ du $ on $U$ by $ du = dx_1 dx_2 dx_3 dx_4 dx_5 $ for
\[
  u = \exp M( x_1 E_{12} + x_4 E_{23} + x_5 E_{13}, \, x_2 e_1, \, x_3 e_3 ).
\]
The integral converges absolutely for $ {\rm Re}(s)>1 $, and $ M(s) f $ belongs to $ I_{\ve}(1-s) $ because of $ \delta_{P}(p) = |\det m(p)|^3 $.
The operator $ M(s) $ commutes with the right translations by $G$.
If $ f_s \in I_{\ve}(s) $ is $K$-finite and its restriction to $K$ does not depend on $s$, then $ M(s) f_s $ is continued meromorphically to all $ s \in \C $
(see \cite{Sc}, \cite{Kn2} for the basic properties of intertwining operators).

For $ X \in \g $ and a smooth function $f$ on $G$ we put $ (X \cdot f)(g) = \frac{d}{dt} f(g \exp(tX)) |_{t=0} $, and
extend this to $ X \in \g_{\C} $ by linearity. If $ f \in I_{\ve}(s) $ is $K$-finite, then $ X \cdot f $ is a $K$-finite element of $ I_{\ve}(s) $, and
\begin{align} \label{eqn:M_X}
   M(s) ( X \cdot f ) = X \cdot ( M(s) f ) \qquad (X \in \g_{\C}),
\end{align}
because $ M(s) $ commutes with the right translations.

To compute $ M(s) $ on $K$-finite vectors we use the factorization of $ M(s) $ into operators of rank one.
We define the homomorphisms $ \phi_i : {\rm SL}_2(\R) \to G $ $ (i=1,2) $ by
\[
  \phi_1(g) = \ell(g), \qquad \phi_2(g) = \iota \Bigl( \begin{pmatrix} g & 0 \\ 0 & 1 \end{pmatrix} \Bigr).
\]
Then $ \phi_i \bigl( \begin{smallmatrix} 1 & x \\ 0 & 1 \end{smallmatrix} \bigr) = \chi_{\alpha_i}(x) $ for $ x \in \R $, and
for $ k_{\theta} = \begin{pmatrix} \cos \theta & \sin \theta \\ - \sin \theta & \cos \theta \end{pmatrix} $ $ (\theta \in \R) $ we have
\[
  \phi_1(k_{\theta}) = \exp( \theta M(0,e_2,e_2) ), \qquad \phi_2(k_{\theta}) = \iota \Bigl( \begin{pmatrix} \cos \theta & \sin \theta & 0 \\ - \sin \theta & \cos \theta & 0 \\ 0 & 0 & 1 \end{pmatrix} \Bigr).
\]
In particular $ \phi_i(k_{\pi/2}) = w_{\alpha_i} $.
We put
\[
   q_n(z) = \frac{ \GR(z) \GR(z+1) }{ \GR(z+1+n) \GR(z+1-n) } \qquad (n \in \Z, \ z \in \C).
\]
The formula
\[
  \int_{\R} (1+\sqrt{-1}x)^{-a} (1-\sqrt{-1}x)^{-b} dx = \frac{ 2^{2-a-b} \pi \, \Gamma(a+b-1) }{ \Gamma(a) \Gamma(b) } \qquad ({\rm Re}(a+b) > 1)
\]
(cf. \cite{GR}) with $ a = \frac{z+1-n}{2} $ and $ b = \frac{z+1+n}{2} $ implies
\begin{align} \label{eqn:rank_one}
  \int_{\R} (1+x^2)^{-(z+1)/2} \Bigl( \frac{ x-\sqrt{-1} }{ \sqrt{1+x^2} } \Bigr)^n dx = (-\sqrt{-1})^n q_n(z)
\end{align}
for $ {\rm Re}(z) >0 $ and $ n \in \Z $.

Let $ (\tau,V_{\tau}) $ be a finite-dimensional representation of $K$.
For $ i=1,2 $, $ m \in \Z $ and $ v \in V_{\tau} $, we put
\[
  v_m^{(i)} = \frac{1}{2\pi} \int_0^{2\pi} e^{-\sqrt{-1} m \theta} \, \tau(\phi_i(k_{\theta})) v \,d\theta.
\]
Then $ \tau(\phi_i(k_{\theta})) v_m^{(i)} = e^{\sqrt{-1} m \theta} v_m^{(i)} $ and $ v = \sum_{m \in \Z} v_m^{(i)} $, where the sum is finite.
We define the operator $ T_i(z) $ on $ V_{\tau} $ by
\[
   T_i(z) v = \sum_{m \in \Z} (\sqrt{-1})^m q_m(z) \, v_m^{(i)}.
\]

\begin{lem} \label{lem:factorization}
Let $ B $ be a $K$-invariant bilinear form on $ V_{\tau} $, and $ v \in V_{\tau} $ a vector such that $ \tau(p) v = \sgn(\det m(p))^{\ve} v $ for $ p \in M \cap K $.
For $ v' \in V_{\tau} $, let $ f_s $ be the element of $ I_{\ve}(s) $ such that
\[
   f_s(k) = B(\tau(k)v', v) \qquad (k \in K).
\]
Then we have
\[
   (M(s) f_s)(k) = B\bigl( \tau(k)v', \, T_2(s-1) T_1(3s-2) T_2(2s-1) T_1(3s-1) T_2(s) v \bigr) \qquad (k \in K).
\]
\end{lem}

\bpf
Let $ N_B $ be the maximal unipotent subgroup of $G$ corresponding to the positive roots.
Every $ F \in I_{\ve}(s) $ satisfies
$ F(a n g) = a^{\Lambda+\rho} F(g) $ for $ a \in \exp(\a) $ and $ n \in N_B $,
where $ \rho = 5\alpha_1+3\alpha_2 $ is half the sum of the positive roots and
$ \Lambda = (s+1)(3\alpha_1+2\alpha_2) - \rho = (3s-2) \alpha_1 + (2s-1) \alpha_2 $.
Thus $ I_{\ve}(s) $ is a subspace of a principal series representation of $G$ and
$ M(s) $ is the restriction of the standard intertwining operator attached to $ w_0 $.
Let $ \sigma_i $ be the simple reflection for $ \alpha_i $. Then $ \sigma_2 \sigma_1 \sigma_2 \sigma_1 \sigma_2 $ is a reduced expression of the reflection for $ 3\alpha_1+2\alpha_2 $,
and the intertwining operator is the composite $ A_{i_5} \circ A_{i_4} \circ A_{i_3} \circ A_{i_2} \circ A_{i_1} $ of five operators of the form
\[
   (A_i F)(g) = \int_{\R} F( w_{\alpha_i}^{-1} \chi_{\alpha_i}(x) g) \,dx,
\]
where $ (i_1,i_2,i_3,i_4,i_5) = (2,1,2,1,2) $ (see \cite{Sc}, \cite[Chapter VII]{Kn2}).
Indeed, the composite is the integral of $ F(w_0^{-1} u g) $ over $ u = \exp(x_1 X_1) \cdots \exp(x_5 X_5) $ with respect to $ dx_1 \cdots dx_5 $,
where $ X_j = \Ad( w_{\alpha_{i_5}} \cdots w_{\alpha_{i_{j+1}}} ) E_{\alpha_{i_j}} $, and we have
\[
  (X_1,X_2,X_3,X_4,X_5) = \bigl( M(E_{23},0,0), \, M(0,0,e_3), \, -M(E_{13},0,0), \, M(0,e_1,0), \, M(E_{12},0,0) \bigr),
\]
which is compatible with our normalization of $ du $.
In $ {\rm SL}_2(\R) $ we have
\[
  k_{\pi/2}^{-1} \begin{pmatrix} 1 & x \\ 0 & 1 \end{pmatrix}
   = \begin{pmatrix} (1+x^2)^{-1/2} & * \\ 0 & (1+x^2)^{1/2} \end{pmatrix} k_{\theta}, \qquad e^{\sqrt{-1} \theta} = \frac{ x-\sqrt{-1} }{ \sqrt{1+x^2} }.
\]
Hence, if $F$ satisfies $ F(ang) = a^{\la+\rho} F(g) $ with $ \la \in {\rm Hom}_{\R}(\a,\C) $ and
$ F(k) = B(\tau(k)v', v) $ on $K$ with $ v \in V_{\tau} $, then
\[
  (A_iF)(k) = \int_{\R} (1+x^2)^{-(\langle \la, \alpha_i^{\vee} \rangle+1)/2} F( \phi_i(k_{\theta}) k) \,dx = B\bigl( \tau(k)v', \, T_i(\langle \la, \alpha_i^{\vee} \rangle) v \bigr)  \qquad (k \in K)
\]
by (\ref{eqn:rank_one}), $ q_{-m}(z) = q_m(z) $ and
\[
  F(\phi_i(k_{\theta}) k) = B\bigl( \tau(k)v', \, \tau(\phi_i(k_{\theta}))^{-1} v \bigr) = \sum_{m \in \Z} e^{-\sqrt{-1}m \theta} \, B\bigl( \tau(k)v', \, v_m^{(i)} \bigr).
\]
Here $ \langle \la, \alpha_i^{\vee} \rangle $ is the value of $ \la $ at the coroot $ \alpha_i^{\vee} = d\phi_i({\rm diag}(1,-1)) $ of $ \alpha_i $, and we have $ \langle \rho, \alpha_i^{\vee} \rangle = 1 $.
The operator $ A_{i_j} $ is applied to functions $F$ satisfying $ F(ang) = a^{\Lambda_j+\rho} F(g) $, where
$ \Lambda_1 = \Lambda $ and $ \Lambda_{j+1} = \sigma_{i_j} \Lambda_j $. Since
\[
  \bigl( \langle \Lambda_1, \alpha_2^{\vee} \rangle, \, \langle \Lambda_2, \alpha_1^{\vee} \rangle, \, \langle \Lambda_3, \alpha_2^{\vee} \rangle, \, \langle \Lambda_4, \alpha_1^{\vee} \rangle, \, \langle \Lambda_5, \alpha_2^{\vee} \rangle \bigr) = (s, \, 3s-1, \, 2s-1, \, 3s-2, \, s-1),
\]
we obtain the assertion.
\epf

%%%%%%%%%%%%%%%%%%%%%%%%
\subsection{The $K$-types $ V_{(0,0)} $ and $ V_{(2,1)} $}

\begin{prop} \label{prop:c_21}
{\rm (i)} We have $ M(s) f_s^{\circ} = c_{(0,0)}(s) f_{1-s}^{\circ} $ with
\[
  c_{(0,0)}(s) = \frac{ \GR(s-1) \GR(2s-1) \GR(3s-2) }{ \GR(s+1) \GR(2s) \GR(3s) }.
\]
{\rm (ii)} For $ u \in U_1 $, we have $ M(s) f_{s,u} = \dfrac{2-s}{s+1} \, c_{(0,0)}(s) f_{1-s,u} $.
\end{prop}

\bpf
(i) On the trivial representation $ V_{(0,0)} = \C $ of $K$, the operator $ T_i(z) $ acts by the scalar $ q_0(z) = \GR(z)/\GR(z+1) $.
Therefore Lemma \ref{lem:factorization} with $ B(v',v) = v'v $ and $ v = v' = 1 $ gives
\[
  M(s) f_s^{\circ} = q_0(s-1) q_0(3s-2) q_0(2s-1) q_0(3s-1) q_0(s) f_{1-s}^{\circ} = c_{(0,0)}(s) f_{1-s}^{\circ}.
\]
This is the Gindikin-Karpelevich formula.

\noindent
(ii) We claim that
\begin{align} \label{eqn:p_action}
   j(u) \cdot f_s^{\circ} = (s+1) f_{s,u} \qquad (u \in U_1).
\end{align}
Let $ X \in \g $ and $ k \in K $, and decompose $ Y = \Ad(k)X $ as $ Y = H + N + Z $ with $ H = H(h_1,h_2,h_3) \in \a $, $ N \in \mathfrak{n}_B $ and $ Z \in \k $,
where $ \mathfrak{n}_B $ is the sum of the root spaces for the positive roots.
The function $ f_s^{\circ} $ is right $K$-invariant and left invariant under $ \exp(\mathfrak{n}_B) $, and $ f_s^{\circ}(\exp H) = e^{(s+1)(h_1-h_3)} $. Hence
\[
  (X \cdot f_s^{\circ})(k) = \frac{d}{dt} f_s^{\circ}(\exp(tY)) \Big|_{t=0} = (s+1) (h_1-h_3).
\]
Since the diagonal entries of $N$ and $Z$ vanish, we have $ h_1-h_3 = a_{11}-a_{33} = \eta(Y) $ if $ Y = M((a_{ij}),b,-b) \in \p $.
Thus $ (X \cdot f_s^{\circ})(k) = (s+1) \, \eta(\Ad(k)X) $ for $ X \in \p $, and hence for $ X \in \p_{\C} $ by linearity. The case $ X = j(u) $ is (\ref{eqn:p_action}).
Combining (\ref{eqn:M_X}) with (i) and (\ref{eqn:p_action}), we obtain
\[
  (s+1) M(s) f_{s,u} = j(u) \cdot ( M(s) f_s^{\circ} ) = c_{(0,0)}(s) \, j(u) \cdot f_{1-s}^{\circ} = (2-s) c_{(0,0)}(s) f_{1-s,u}
\]
for $ u \in U_1 $, which proves the assertion.
\epf

%%%%%%%%%%%%%%%%%%%%%%%%
\subsection{The $K$-types $ V_{(\kappa,\kappa)} $}

\begin{prop} \label{prop:c_kk}
For $ u \in U_\kappa $, we have $ M(s) f^{(\kappa)}_{s,u} = c_{(\kappa,\kappa)}(s) f^{(\kappa)}_{1-s,u} $ with
\[
  c_{(\kappa,\kappa)}(s) = \frac{ \GR(s-1) \GR(s) \GR(2s-1) \GR(3s-2) \GR(3s-1) }{ \GR(s-\kappa) \GR(s+\kappa+1) \GR(2s) \GR(3s-1-\kappa) \GR(3s+\kappa) }.
\]
\end{prop}

For the proof we need two lemmas.
Recall that $ \tau_{(\kappa,\kappa)} = \tau_\kappa \circ \vr $. By the definition of $ \vr $ we have $ \vr(\phi_i(k_{\theta})) = r_i(\theta) $ $(i=1,2)$ with
\[
  r_1(\theta) = \begin{pmatrix} \cos \theta & 0 & -\sin \theta \\ 0 & 1 & 0 \\ \sin \theta & 0 & \cos \theta \end{pmatrix}, \qquad
  r_2(\theta) = \begin{pmatrix} \cos \theta & \sin \theta & 0 \\ -\sin \theta & \cos \theta & 0 \\ 0 & 0 & 1 \end{pmatrix}.
\]
Note that $ u_{(0,\kappa,0)} $ is fixed by $ \tau_\kappa(r_1(\theta)) $, and $ u_{(0,0,\kappa)} $ is fixed by $ \tau_\kappa(r_2(\theta)) $.

Let $ T_i(z) $ $ (i=1,2) $ be the operators on $ V_{(\kappa,\kappa)} = U_\kappa $ defined in \S \ref{subsec:intertwining}.
The substitution $ x = \cot \theta $ in (\ref{eqn:rank_one}) gives
$ \int_0^{\pi} (\sin \theta)^{z-1} e^{\sqrt{-1} m \theta} \,d\theta = (\sqrt{-1})^m q_m(z) $ for $ {\rm Re}(z) > 0 $ and $ m \in \Z $, and hence
\begin{align} \label{eqn:T_integral}
   T_i(z) u = \int_0^{\pi} (\sin \theta)^{z-1} \, \tau_\kappa(r_i(\theta)) u \,d\theta \qquad ({\rm Re}(z) > 0).
\end{align}
Moreover, the matrix
\[
  h_0 = \begin{pmatrix} -1 & 0 & 0 \\ 0 & 0 & 1 \\ 0 & 1 & 0 \end{pmatrix} \in {\rm SO}(3)
\]
satisfies $ h_0^2 = 1_3 $, $ h_0 \, r_1(\theta) \, h_0 = r_2(\theta) $ and $ h_0 e_2 = e_3 $, and hence
\begin{align} \label{eqn:T_h0}
   \tau_\kappa(h_0) \, T_1(z) \, \tau_\kappa(h_0) = T_2(z), \qquad \tau_\kappa(h_0) u_{(0,\kappa,0)} = u_{(0,0,\kappa)}.
\end{align}

\begin{lem} \label{lem:braid}
As operators on $ U_\kappa $ depending meromorphically on $ (x,y) \in \C^2 $, we have
\[
  T_2(y) T_1(x+y) T_2(x) = T_1(x) T_2(x+y) T_1(y).
\]
\end{lem}

\bpf
We may assume $ {\rm Re}(x)>0 $ and $ {\rm Re}(y) > 0 $. By (\ref{eqn:T_integral}), the left hand side is equal to
\[
  \int_0^{\pi} \!\! \int_0^{\pi} \!\! \int_0^{\pi} (\sin a)^{y-1} (\sin b)^{x+y-1} (\sin c)^{x-1} \, \tau_\kappa(g) \,da \, db \, dc, \qquad g = r_2(a) r_1(b) r_2(c).
\]
The entries of $ g = (g_{ij}) $ satisfy $ g_{23} = \sin a \sin b $, $ g_{32} = \sin b \sin c $ and $ g_{33} = \cos b $, and
the map $ (a,b,c) \mapsto g $ is a bijection of $ (0,\pi)^3 $ onto $ \Omega = \{ g \in {\rm SO}(3) \mid g_{23} > 0, \ g_{32} > 0 \} $;
indeed, we have $ (\cos a, \sin a) = (-g_{13},g_{23})/\sin b $ and $ (\cos c, \sin c) = (g_{31},g_{32})/\sin b $.
Since $ \sin b \,da \,db \,dc $ is a Haar measure $ dg $ of $ {\rm SO}(3) $ in the Euler angles $ (a,b,c) $, we get
\[
  T_2(y) T_1(x+y) T_2(x) = \int_{\Omega} g_{23}^{y-1} g_{32}^{x-1} \, \tau_\kappa(g) \,dg.
\]
By (\ref{eqn:T_h0}), the right hand side of the lemma is $ \tau_\kappa(h_0) \, T_2(x) T_1(x+y) T_2(y) \, \tau_\kappa(h_0) $, which is equal to
\[
  \int_{\Omega} g_{23}^{x-1} g_{32}^{y-1} \, \tau_\kappa(h_0 \, g \, h_0) \,dg = \int_{\Omega} g_{23}^{y-1} g_{32}^{x-1} \, \tau_\kappa(g) \,dg,
\]
because the map $ g \mapsto h_0 \, g \, h_0 $ exchanges $ g_{23} $ and $ g_{32} $, and preserves $ \Omega $ and $ dg $.
\epf

\begin{lem} \label{lem:two_step}
For $ t \in \C $ we put
\[
  d_\kappa(t) = \frac{ \GR(t-1) \GR(t) }{ \GR(t-\kappa) \GR(t+\kappa+1) }.
\]
Then, as meromorphic functions of $t$, we have
\[
  T_1(t-1) T_2(t) u_{(0,\kappa,0)} = d_\kappa(t) u_{(0,0,\kappa)}, \qquad T_2(t-1) T_1(t) u_{(0,0,\kappa)} = d_\kappa(t) u_{(0,\kappa,0)}.
\]
\end{lem}

\bpf
By (\ref{eqn:T_h0}), the second formula follows from the first one. To prove the first formula, we may assume $ {\rm Re}(t) > 1 $.
Since $ (\tau_\kappa(g) u_{(0,\kappa,0)})(z) = (z g e_2)^\kappa $ for $ g \in {\rm SO}(3) $,
(\ref{eqn:T_integral}) implies that $ T_1(t-1) T_2(t) u_{(0,\kappa,0)} $ is the image in $ U_\kappa $ of the polynomial
\[
  F(z) = \int_0^{\pi} \!\! \int_0^{\pi} (\sin a)^{t-2} (\sin b)^{t-1} (zv)^\kappa \,da \,db
\]
with $ v = r_1(a) r_2(b) e_2 = {}^t ( \cos a \sin b, \, \cos b, \, \sin a \sin b) $.
When $ (a,b) $ runs through $ (0,\pi)^2 $, the vector $ v = {}^t(v_1,v_2,v_3) $ runs through $ S_+ = \{ v \in \R^3 \mid {}^t v v = 1, \ v_3 > 0 \} $ once,
and $ \sin b \,da \,db $ is the surface element $ dS(v) $. Hence
\[
  F(z) = \int_{S_+} v_3^{t-2} \, (zv)^\kappa \,dS(v).
\]
Since $ S_+ $, $ dS(v) $ and $ v_3 $ are invariant under $ v \mapsto r_2(\theta) v $, we have $ F(z r_2(\theta)) = F(z) $, so that $F$ is 
of the form $ F(z) = \sum_{0 \le j \le [\kappa/2]} c_j (z_1^2+z_2^2)^j z_3^{\kappa-2j} $.
Since $ z_1^2+z_2^2+z_3^2 = 0 $ on $U_\kappa $,
the image of $F$ in $ U_\kappa $ is $ C \, u_{(0,0,\kappa)} $ with a constant $C$.
To determine $C$, let $ z^{\circ} = (1,0,-\sqrt{-1}) $. Since $ z^{\circ} $ is a zero of $ z_1^2+z_2^2+z_3^2 $, the value $ u(z^{\circ}) $ is well defined for $ u \in U_\kappa $,
and we have $ (-\sqrt{-1})^\kappa \, C = F(z^{\circ}) $. By $ z^{\circ} v = e^{-\sqrt{-1} a} \sin b $, we get
\[
  F(z^{\circ}) = \int_0^{\pi} (\sin a)^{t-2} e^{-\sqrt{-1} \kappa a} \,da \cdot \int_0^{\pi} (\sin b)^{t+\kappa-1} \,db = (-\sqrt{-1})^\kappa \, q_\kappa(t-1) \, q_0(t+\kappa),
\]
and hence
\[
  C = \frac{ \GR(t-1) \GR(t) }{ \GR(t+\kappa) \GR(t-\kappa) } \cdot \frac{ \GR(t+\kappa) }{ \GR(t+\kappa+1) } = d_\kappa(t).
\]
\epf

\smallskip

\noindent
{\it Proof of Proposition \ref{prop:c_kk}.}
Since $ f^{(\kappa)}_{s,u}(k) = B_\kappa(\tau_{(\kappa,\kappa)}(k)u, u_{(0,\kappa,0)}) $ for $ k \in K $ and $ B_\kappa $ is $K$-invariant, Lemma \ref{lem:factorization} implies
\[
  (M(s) f^{(\kappa)}_{s,u})(k) = B_\kappa \bigl( \tau_{(\kappa,\kappa)}(k) u, \, u_s' \bigr), \qquad
  u_s' = T_2(s-1) T_1(3s-2) T_2(2s-1) T_1(3s-1) T_2(s) u_{(0,\kappa,0)}.
\]
Hence it suffices to show that $ u_s' = c_{(\kappa,\kappa)}(s) u_{(0,\kappa,0)} $.
Since $ 3s-1 = s+(2s-1) $, Lemma \ref{lem:braid} with $ (x,y) = (s,2s-1) $ implies
\[
  u_s' = T_2(s-1) T_1(3s-2) \cdot T_1(s) T_2(3s-1) T_1(2s-1) u_{(0,\kappa,0)}.
\]
We have $ T_1(2s-1) u_{(0,\kappa,0)} = q_0(2s-1) u_{(0,\kappa,0)} $ with $ q_0(2s-1) = \GR(2s-1)/\GR(2s) $, and $ T_1(3s-2) $ commutes with $ T_1(s) $.
By Lemma \ref{lem:two_step} with $ t = 3s-1 $ and with $ t=s $, we get
\begin{align*}
  T_2(s-1) T_1(s) \cdot T_1(3s-2) T_2(3s-1) u_{(0,\kappa,0)}
 & = d_\kappa(3s-1) \, T_2(s-1) T_1(s) u_{(0,0,\kappa)} \\
 & = d_\kappa(3s-1) d_\kappa(s) \, u_{(0,\kappa,0)}.
\end{align*}
Therefore $ u_s' = \dfrac{ \GR(2s-1) }{ \GR(2s) } \, d_\kappa(3s-1) d_\kappa(s) \, u_{(0,\kappa,0)} = c_{(\kappa,\kappa)}(s) u_{(0,\kappa,0)} $.
\epf

%%%%%%%%%%%%%%%%%%%%%%%%
\subsection{The $K$-types $ V_{(\kappa,\kappa-1)} $} \label{subsec:c_kk1}

Let $ \kappa \ge 2 $ and $ \ve \in \{0,1\} $ with $ \ve \equiv \kappa-1 \pmod 2 $.
In this subsection we compute $ M(s) $ on the sections $ f^{(\kappa,\kappa-1)}_{s,u} \in I_{\ve}(s) $ defined in \S \ref{subsec:sections} (4).

\begin{prop} \label{prop:c_kk1} {\rm (\cite[Proposition 3.5]{FHWZ})}
For $ u \in U_\kappa $, we have $ M(s) f^{(\kappa,\kappa-1)}_{s,u} = c_{(\kappa,\kappa-1)}(s) f^{(\kappa,\kappa-1)}_{1-s,u} $ with
\[
  c_{(\kappa,\kappa-1)}(s) = \frac{ \kappa+2-3s }{ 3s+\kappa-1 } \, c_{(\kappa-1,\kappa-1)}(s).
\]
\end{prop}

On $ V_{(\kappa,\kappa-1)} $ the group $K$ does not act through $ \vr $, and Lemma \ref{lem:braid} is not available.
Instead, as in the proof of Proposition \ref{prop:c_21} (ii), we use (\ref{eqn:M_X}), together with
the formula of Frahm, van Haastrecht, Weiske and Zhang \cite{FHWZ} for the action of $ \p_{\C} $ on the $K$-types of the degenerate principal series.
The notation of \cite{FHWZ} corresponds to ours as follows.

\smallskip

\noindent
(a) The group considered in \cite{FHWZ} is the adjoint group of $ \g $, which is isomorphic to $G$.
The parabolic subgroup $ MAN $ of \cite{FHWZ} is our $ P $: the groups $A$ and $N$ of \cite{FHWZ} are $ \exp(\R H_2) = \{ \ell(r 1_2) \mid r>0 \} $ and $U$,
the group $M$ of \cite{FHWZ} is $ \{ \ell(h) \mid h \in {\rm GL}_2(\R), \ \det h = \pm 1 \} $, and
the character $ \sgn $ of the latter group is $ \ell(h) \mapsto \det h $.

\noindent
(b) For $ \ve \in \{0,1\} $ and $ s' \in \C $, the representation $ I(\ve,s') $ of \cite[(1.1)]{FHWZ} is realized on the functions $F$ on $G$ such that
\[
   F(g \, p) = \sgn(\det m(p))^{\ve} \, |\det m(p)|^{-s'} F(g) \qquad (g \in G, \ p \in P),
\]
on which $G$ acts by the left translation; in the notation of \cite{FHWZ} the exponent is $ \nu = 2s' E^* $, where $ E = H_2 $, and we have $ |\det m(\exp(tH_2))| = e^{2t} $.
Hence $ f \mapsto f^{\vee} $ with $ f^{\vee}(g) = f(g^{-1}) $ identifies $ I_{\ve}(s) $ with $ I(\ve,s') $ for $ s' = s+1 $.
This identification is compatible with the restriction to $K$.

\noindent
(c) The irreducible representation of $K$ denoted by $ \sigma(n,m) $ in \cite{FHWZ} is $ V_{(\la_1,\la_2)} $ with $ n = \la_1+\la_2 $ and $ m = \la_1-\la_2 $.
For example, $ \p_{\C} = V_{(2,1)} $ is $ \sigma(3,1) $, and we have $ V_{(\kappa-1,\kappa-1)} = \sigma(2\kappa-2,0) $ and $ V_{(\kappa,\kappa-1)} = \sigma(2\kappa-1,1) $.

\noindent
(d) Let $ \ve \equiv \kappa-1 \pmod 2 $. The $K$-types $ \sigma(2\kappa-2,0) $ and $ \sigma(2\kappa-1,1) $ occur in $ I(\ve,s') $ with multiplicity one, and
the corresponding vectors $ v_{2\kappa-2,0}(s',0) $ and $ v'_{2\kappa-1,1}(s',0) $ of \cite[Lemma 2.2]{FHWZ}, which are fixed by the identity component of $ M \cap K $, do not depend on $ s' $;
note that $ a(2\kappa-2,0) = 0 $, $ r(2\kappa-2,0) = \kappa-1 $ and $ a(2\kappa-1,1) = 1 $ in the notation of \cite{FHWZ}.
By \cite[(2.1)]{FHWZ}, the derivatives along $ \p_{\C} $ of the matrix coefficients of $ \sigma(2\kappa-2,0) $ in $ I(\ve,s') $ are
matrix coefficients of $ \p_{\C} \otimes \sigma(2\kappa-2,0) $ with respect to a vector fixed by the identity component of $ M \cap K $, and
the formula \cite[(2.5)]{FHWZ} with $ (n,m,k) = (2\kappa-2,0,0) $ says that the component of this vector in $ \sigma(2\kappa-1,1) $ is
\[
  - \frac{ 3s'+\kappa-4 }{6} \, v'_{2\kappa-1,1}(s',0).
\]

\smallskip

\noindent
{\it Proof of Proposition \ref{prop:c_kk1}.}
We identify the $K$-finite vectors of $ I_{\ve}(s) $ with their restrictions to $K$, and
denote by $ {\rm pr} $ the projection onto the $ V_{(\kappa,\kappa-1)} $-isotypic component.
Since $ 3s'+\kappa-4 = 3s+\kappa-1 $ for $ s' = s+1 $, it follows from (b), (c) and (d) that
\begin{align} \label{eqn:kk1_pr}
  {\rm pr} \bigl( X \cdot f^{(\kappa-1)}_{s,u'} \bigr) = (3s+\kappa-1) \, F_{X,u'} \qquad (X \in \p_{\C}, \ u' \in U_{\kappa-1}),
\end{align}
where $ F_{X,u'} $ is a function on $K$ which does not depend on $s$, and $ F_{X,u'} \neq 0 $ for some $X$ and $u'$.
Moreover, since $ V_{(\kappa,\kappa-1)} $ occurs in $ I_{\ve}(s) $ with multiplicity one and $ M(s) $ commutes with the action of $K$,
there is a meromorphic function $ c_{(\kappa,\kappa-1)}(s) $ such that $ M(s) f = c_{(\kappa,\kappa-1)}(s) f' $
for all $ f \in I_{\ve}(s) $ and $ f' \in I_{\ve}(1-s) $ in this $K$-type with the same restriction to $K$.
In particular, $ M(s) f^{(\kappa,\kappa-1)}_{s,u} = c_{(\kappa,\kappa-1)}(s) f^{(\kappa,\kappa-1)}_{1-s,u} $ for $ u \in U_\kappa $.
By (\ref{eqn:M_X}) and Proposition \ref{prop:c_kk} for $ \kappa-1 $, we have
\[
  M(s) \bigl( X \cdot f^{(\kappa-1)}_{s,u'} \bigr) = c_{(\kappa-1,\kappa-1)}(s) \, X \cdot f^{(\kappa-1)}_{1-s,u'}.
\]
We take the $ V_{(\kappa,\kappa-1)} $-isotypic components of both sides and use (\ref{eqn:kk1_pr}) for $s$ and for $ 1-s $. Then
\[
  (3s+\kappa-1) \, c_{(\kappa,\kappa-1)}(s) \, F_{X,u'} = (\kappa+2-3s) \, c_{(\kappa-1,\kappa-1)}(s) \, F_{X,u'},
\]
which proves the assertion. \epf

\begin{rem} \label{rem:FHWZ}
In \cite[\S 3]{FHWZ} the Knapp-Stein intertwining operators $ I(\ve,s') \to I(\ve,3-s') $ are described on all $K$-types:
with respect to suitable bases they are given by upper triangular matrices, and their diagonal entries are determined up to the normalization of the operators.
Under the correspondence above with $ s' = s+1 $, the relation between $ c_{(\kappa,\kappa-1)}(s) $ and $ c_{(\kappa-1,\kappa-1)}(s) $ in Proposition \ref{prop:c_kk1} is \cite[Proposition 3.5, (3.11)]{FHWZ} for $ (n,m) = (2\kappa-2,0) $, and
the relation $ c_{(\kappa+2,\kappa+2)}(s)/c_{(\kappa,\kappa)}(s) = (\kappa+2-s)(\kappa+3-3s)/((s+\kappa+1)(3s+\kappa)) $, which follows from Proposition \ref{prop:c_kk}, is \cite[Lemma 3.2, (3.3)]{FHWZ}.
What we need in addition are the functions $ c_{(0,0)}(s) $ and $ c_{(1,1)}(s) $, which give the normalization of $ M(s) $ on $ I_0(s) $ and $ I_1(s) $.
\end{rem}

%%%%%%%%%%%%%%%%%%%%%%%%
\subsection{Proof of Theorem \ref{thm:test}} \label{subsec:proof_main}

The assertions (i), (ii), (iii), (iv) follow from Theorems \ref{thm:sph}, \ref{thm:ns}, \ref{thm:gps}, \ref{thm:kk1} and the definition of the normalized sections.
Let us prove the first assertion of (v).
By Proposition \ref{prop:c_21} (i) we have $ M(s) f_s^{\circ *} = c_{(0,0)}(s) \GR(s+1) \GR(2s) \GR(3s) f_{1-s}^{\circ} = n_0(s) f_{1-s}^{\circ *} $.
Since $ \GR(s+3)/\GR(s+1) = (s+1)/(2\pi) $ and $ \GR(4-s)/\GR(2-s) = (2-s)/(2\pi) $, Proposition \ref{prop:c_21} (ii) implies $ M(s) f_{s,u}^* = n_0(s) f_{1-s,u}^* $.
Let us consider $ f^{(\kappa)*}_{s,u} $. By Proposition \ref{prop:c_kk}, it suffices to show
\[
  c_{(\kappa,\kappa)}(s) \frac{ \GR(s+\kappa+1) \GR(2s) \GR(3s+\kappa) }{ \GR(2-s+\kappa) \GR(2-2s) \GR(3-3s+\kappa) } = n_{\ve}(s)
\]
for $ \ve \in \{0,1\} $ with $ \ve \equiv \kappa \pmod 2 $. The left hand side is
\[
  \frac{ \GR(s-1) \GR(s) \GR(2s-1) \GR(3s-2) \GR(3s-1) }{ \GR(s-\kappa) \GR(2-s+\kappa) \, \GR(2-2s) \, \GR(3s-1-\kappa) \GR(3-3s+\kappa) }.
\]
By the reflection formula $ \GR(z) \GR(2-z) = 1/ \sin (\pi z/2) $ we have
$ \GR(z-\kappa) \GR(2-z+\kappa) = \GR(z-\ve) \GR(2-z+\ve) $ up to the sign $ (-1)^{(\kappa-\ve)/2} $.
We apply this for $ z=s $ and $ z = 3s-1 $; the signs cancel and we get
\[
  \frac{ \GR(s-1) \GR(s) \GR(2s-1) \GR(3s-2) \GR(3s-1) }{ \GR(s-\ve) \GR(2-s+\ve) \, \GR(2-2s) \, \GR(3s-1-\ve) \GR(3-3s+\ve) } = n_{\ve}(s).
\]
Finally, the assertion for $ f^{(\kappa,\kappa-1)*}_{s,u} $ with $ \kappa \ge 2 $ and $ \ve \equiv \kappa-1 \pmod 2 $ follows from
Proposition \ref{prop:c_kk1} and the above identity for $ \kappa-1 $ in the same way as that for $ f_{s,u}^* $,
since $ \GR(3s+\kappa+1)/\GR(3s+\kappa-1) = (3s+\kappa-1)/(2\pi) $ and $ \GR(\kappa+4-3s)/\GR(\kappa+2-3s) = (\kappa+2-3s)/(2\pi) $.

For the second assertion of (v), let $ C $ be the constant such that $ Z(s,W,f_s^*) = C \, L(s,\pi,\Ad) $. Then
\[
  Z(1-s,W,M(s)f_s^*) = n_{\ve}(s) Z(1-s,W,f_{1-s}^*) = n_{\ve}(s) \, C \, L(1-s,\pi,\Ad),
\]
which implies the assertion. \epf

%%%%%%%%%
%%%%%%%%%%%%%%%%%%%%%%%%%%%%%%%%%%%%%%%%%%%%%%%%%%%%%%%%%%%%%%%%%%%%%%%%%
%%%%%%%%%%%%%%%%%%%%%%%%%%%%%%%%%%%%%%%%%%%%%%%%%%

\end{document}